\documentclass[a4paper,10pt]{article} 
\usepackage{graphicx}
\usepackage{xcolor}
\usepackage{latexsym}
\usepackage{amssymb}
\usepackage{amsfonts}
\usepackage{amsmath}
\usepackage[all]{xy}

\newtheorem{defi}{Definition}[section]
\newtheorem{coro}[defi]{Corollary}
\newtheorem{exem}[defi]{Example}

\newtheorem{lema}[defi]{Lemma}

\newtheorem{prop}[defi]{Proposition}
\newtheorem{teor}[defi]{Theorem}
\newtheorem{obs}[defi]{Remark}
\newtheorem{obss}[defi]{Remarks}

\newtheorem{notacion}[defi]{Notation}

\newcommand{\huc}{\hspace*{.1cm}}

\newcommand{\n}{\neg} 

\newcommand{\su}{\mbox{$\huc\subseteq\huc$}}

\newcommand{\dm}{\noindent{\underline{Proof:} }}

\newcommand{\bc}{\begin{center}}
\newcommand{\ec}{\end{center}}

\newcommand{\lc}{{{\mathcal L}}}

\newcommand{\p}{{{\mathcal P}}}

\newcommand{\V}{\mathcal V}

\newcommand{\rar}{\rightarrow}

\begin{document}

\title{A constructive completeness proof \\
for the ${FiC}^n$-logics
}
\author{Gabriela Eisenberg;
 V\'\i ctor Fern\'andez\\
\small Basic Sciences Institute (Mathematical Area)\\ 
\small National University of San Juan\\
\small Av. Ignacio de la Roza (Oeste) 230, CP: 5400\\ \small San Juan, Argentina\\
\small E-mail:~{geisenberg@ffha.unsj.edu.ar; vlfernan@ffha.unsj.edu.ar}\\}
\date{\today}

\maketitle

\begin{abstract}

\noindent In this paper we give a sound and complete axiomatics for every logic of the family $\bf{FiC}^n$:=$\{FiC^n\}_{n \in \omega}$, defined in \cite{fer:eis:25}
by means of finite matrices. More specifically, the technique used to prove (in a general way) completeness is an adaptation of L.Kalm\'ar's constructive method. As an additional result, we will demonstrate soundness and completeness of the proposed axiomatics, with respect to a bivaluated, non-homomorphical semantics for the mentioned logics.
\end{abstract}

\

\small


\


\normalsize
%
%
%
%
%
%
%
%

\section{Introduction and Preliminaries}\label{cap.introduccion}

The proof by L. Kalm\'ar of the well-known Completeness Theorem for the classical propositional logic ($CL$), which demonstrates that every tautology is formally provable from a given Hilbert axiom system, was presented in \cite{kal:35} (see \cite{men:97} for a version using a more updated notation). 
Compared with other proofs of Completeness (such as the given by E. Post, or the provided by A. Lindenbaum), Kalm\'ar's proof is essentially {\it constructive}. In other words, the own syntactic structure of any tautology $\varphi$ provides information on how the formal proof of $\varphi$ is built. Since this paper focuses mostly on the development of this technique, we shall review (informally, for the moment) the main features of this method:

\

\noindent ${\bf (a)}$ First,  for every {\it valuation} $w: L(C) \to \{0,1\}$ (where $L(C)$ is the set of formulas of $CL$), and for every formula $\varphi \in L(C)$, is associated a formula $\varphi^w$.

\noindent ${\bf (b)}$ As a lateral result it holds that, if $\varphi$ is a tautology (in symbols, $\models_{CL}\varphi$) then, for every valuation $w$, $\varphi^w$ = $\varphi$ (that is, the associated formula of a tautology $\varphi$ is always $\varphi$).

\noindent ${\bf (c)}$ From this it can be demonstrated that, if $\alpha_1,\dots,\alpha_m$ are the atomic formulas that appear in a formula $\varphi$, it will always hold that $\alpha_1^w,\dots,\alpha_m^w\vdash_{CL}\varphi^w$. Here, $\vdash_{CL}$ denotes {\it formal provability} (using a specific axiomatics $Ax_{CL}$), as usual. From this, every formula 
$\varphi$ with $m$ atomic formulas will determine $2^m$ formal demonstrations using $Ax_{CL}$. As a particular case, for every valuation $w$ it holds that  $\alpha_1^w,\dots,\alpha_m^w\vdash_{CL}\varphi$, taking into account ${\bf (b)}$. We will informally refer to this result as ``the Technical Lemma of Kalm\'ar{'}s method''. 

\noindent ${\bf (d)}$ As a parallel, syntactic result, Kalm\'ar{'}s method proves that the axiomatics  $Ax_{CL}$ allows ``to delete Hypothesis'', in this sense: it is proved that, if $\Gamma,\n\psi \vdash_{CL}\varphi$ and $\Gamma,\psi\vdash_{CL}\varphi$, then $\Gamma\vdash_{CL}\varphi$. This result will be often mentioned in this paper as the ``Cleaning Lemma of Kalm\'ar{'}s method'', by obvious reasons.

\noindent ${\bf (e)}$ Finally: if $\varphi$ is a tautology with $\alpha_1,\dots,\alpha_m$ atomic formulas then, starting from the $2^m$ formal proofs already mentioned in ${\bf(c)}$, together with the Technical Lemma and the Cleaning Lemma, it can be is effectively built a formal proof for $\varphi$.

\

The method mentioned above was adapted to a wide number of logics, usually defined by finite matrices. In addition, there are general results referred to several properties and to the scope of Kalm\'ar{'}s technique itself (see \cite{lab:51},  \cite{hen:49} or \cite{lop:80}, for instance). Moreover, it was used to prove general Completeness results in infinite families of matrix logics. It is convenient to cite here the work \cite{fer:23}, because it has several points in common with the results that will be presented in the sequel.  On the other hand, this technique has limitations: 
in general, it would not be possible to adapt it to either modal logics or intuitionistic logic, since these cannot be characterized by finite matrices. 
And, in general, this technique does not seem to be adaptable to non-finitary logics. 

With the aim to extend the scope of Kalm\'ar{'}s technique, in this work we will show a Completeness General result for all the logics of the family ${\bf FiC^n}$ of {\it Fibonacci - Ciuciura} logics (or $FiC^n$-logics, for short: see \cite{fer:eis:25}). These logics are a variant of the family ${\bf Ciu^n}$ of $Ciu^n$-logics, defined in \cite{ciu:20}, which are characterized by  {\it bivaluated semantics}. In this context, we will say by the moment that a bivaluation is a special and very simple type of  map, that we will develop later. 

Bivaluated Semantics were also applied in the definition of the $FiC^n$-logics, as we will recall. Now, in \cite{fer:eis:25} was proved that these logics are also characterizable by finite matrices, since (for these logics) there is a connection between matrix valuations and bivaluations. These facts suggest that a strategy to obtain a general proof of completeness relative to every semantics of  $FiC^n$-bivaluations could be the following:  first, Kalm\'ar{'}s method should be applied, in a general way, to each finite matrix that characterize every $FiC^n$-logic (this result was already presented, in a preliminar way, in \cite{eis:fer:25}). Thus, a general Completeness result can be obtained, referred to a certain general axiomatics which is adaptable to every $n \in \omega$. This general ``bridge result'' then will allow to connect, for every $n \in \omega$, a bivaluated semantics with its respective axiomatics. This paper is devoted to develop the mentioned strategy. This approach carries several technical difficulties, mainly by the general treatment that we will need, and taking into in account that the cardinality of the $FiC^n$-matrices to be considered here depends on the well-known Fibonacci sequence, as we will see.

The organization of this paper is as follows: in the next section will be presented the two semantics (Bivaluated and Matrix ones) for the $FiC^n$-logics (together with a brief recall of the motivating family ${\bf Ciu^n}$). After that, a general axiomatics will be presented for these logics, for every $n \in \omega$, and some useful formal proofs will be developed. In Section \ref{0-1-2} we will give Completeness proofs for the logics $FiC^0$, $FiC^1$ and $FiC^2$. This is important by several technical issues that we will mention later. Already in Section \ref{completitud-general} the main, general, result will be showed. By the way: even when that results are general we will proof a certain kind of ``chain of Cleaning Lemmas'', depending on Fibonacci sequence, to be developed here. In the next section, which is very short, we will achieve our aim: we will prove general completeness relating $AX_n$ with the original bivaluated semantics for the $FiC^n$-logics. After that, we will conclude the paper with some comments about the obtained results.

In order to obtain the mentioned results we will use the following notational conventions, by the moment (there will be other ones, to be added along the paper). As a starting point we will consider the set $\omega$ = $\{0,1,\dots\}$. On the other hand, the set of connectives {\it which is common to all the $FiC^n$-logics} is $C$ = $\{\n, \supset\}$, whose arities are the usual. Here $\n$ can be understood as a {\it weak negation}, and $\supset$ can be considered as an {\it implication}. The language (that is, the set of well-formed formulas) determined by $C$ will be indicated by  $L(C)$. Along the article, several secondary connectives will be introduced, always defined in terms of the primitive connectives of $C$. The set of {\it atomic formulas} of $L(C)$ will be denoted by $\V$. Every formula will be denoted by lowercase greek letters $\varphi, \psi, \theta$, and so on. In particular, atomic formulas will be specifically denoted using the greek letter $\alpha$. On the other hand the sets of formulas will be denoted by means of Highercase greek letters ($\Gamma$, $\Delta$, $\Sigma$, etc.). Besides that, we will write $\varphi$ = $\varphi(\alpha_1,\dots,\alpha_m)$ to indicate that the set of atomic formulas that appear in $\varphi$ is included in 
$\{\alpha_1,\dots,\alpha_m\}$.  All these expression will be under/over-indexed, eventually. Bearing this in mind, $\n^k \varphi$ abbreviates  $\underbrace{\n (\n \dots \n (\varphi)\dots)}_{\textrm{$k$ times}}$; $\n^0 \varphi$ is simply $\varphi$. Note here that $\n^k(\n^m \varphi)$ = $\n^{k+m} \varphi$. 

In this context, we consider that a  {\it propositional logic} (often also called {\it Tarskian logic}: see \cite{car:con:16}) with language $L(C)$ is a pair $\lc$ = $(L(C),\vdash)$, where $\vdash\,\subseteq \, \p(L(C)) \times L(C)$ satisfies extensivity $(Ext)$, monotonicity $(Mon)$ and transitivity $(Tran)$. A logic is {\it standard} if, in addition, it satisfies {\it structurality} $(Str)$  (i.e. stability under substitutions) and finiteness $(Fin)$. We assume that all these concepts are well known. In any case, the interested reader may consult them, for example, in \cite{fon:16}.

In the proofs by induction, the expression (IH) refers to the {\it Inductive Hypothesis}, obviously. Finally, we conclude this short introduction indicating that we will use often the Boolean algebra ${\bf 2}$=$(2,\{+,\cdot,-,0,1\})$, where $2$:=$\{0,1\}$ and where the meanings of the binary operations $+$ and $\cdot$ and of the unary operation $-$ are the usual ones. Additionally, it can be defined the operation $\rar: 2^2 \to 2$ by $x \rar y$: = $- x + y$. The symbolic distinction between the boolean operations of ${\bf 2}$ and the connectives of $C$ is necessary, as we will note later.
Moreover, we will use mainly the algebra ${\bf 2}^{\{-,\to\}}$ (the $\{-,\to \}$-reduct of ${\bf 2}$), since it will be convenient to ``codify''the truth-values of the logical matrix to be defined in the next section. 




\section{Bivaluated and Matrix Semantics for the {$FiC^n$}-logics}\label{cap. semántica bivaluada}

As a starting point, we shall define the general concept of bivaluated semantics, since the first characterization of the logics of the ${\bf FiC^n}$ family is presented in this way. For this, we are based on the approach presented in \cite{car:con:16}.

\begin{defi}\label{seman-bival}\rm{A {\it bivaluated semantics} (or a ``semantics of bivaluations'', as a synonym) for the language $L(C)$ is, simply, a non-empty set of functions
$S$ = $\{v_i: L(C) \to 2\}_{i \in I}$. The elements of $S$ are called {\it bivaluations} (of $S$).
The set $S$ defines the consequence relation $\models_S\su\p(L(C)) \times L(C)$ as follows: for every $\Gamma \cup \{\varphi\}\su L(C)$, $\Gamma \models_S \varphi$ if and only if, for every $v \in S$ such that $v(\Gamma) = \{1\}$, it holds that $v(\varphi) = 1$. The {\it logic determined by the semantics of the bivaluations of $S$} is the pair $\lc$ = $(L(C),\models_S)$.}
\end{defi}

Note that, if $S_1$ and $S_2$ are sets of bivaluations and $S_1 \subseteq S_2$, then $\Gamma \models_{S_2} \varphi$ implies $\Gamma \models_{S_1} \varphi$, obviously. Furthermore, it is easy to show that (for any bivalent semantics $S$) $\models_S$ satisfies $(Ext)$, $(Mon)$ and $(Tran)$, and therefore
$\lc$ = $(L(C),\models_S)$ is a well-defined logic. However, we cannot ensure that the properties $(Str)$ and $(Fin)$ are satisfied by $\models_S$. Moreover, we have not yet defined any algebraic structure on the set $2$ = $\{0, 1\}$. Therefore, this type of semantics is very weak.

Bivaluated semantics have been applied, in particular, in the field of paraconsistent logic. For example, the well-known {\it quasi-matrix semantics} of da Costa{'}s family ${\bf \{C_n\}}_{0 \leq n \leq \omega}$ (see \cite{dac:74}, \cite{dac:alv:77}) can be understood as a special case of two-valued semantics. Other examples appear in \cite{ciu:20}, where two hierarchies of paraconsistent logics are defined. Indeed, since one of these hierarchies (called ${\bf Ciu^n}$ here) motivates the definition of the $FiC^n$-logics, we shall define it below, in a rather informal way:

\begin{defi}\label{ciun-bivaluaciones}\rm{Let $n \in \omega$, fixed. A {\it $Ciu^n$-bivaluation} is any map 
\\
$v: L(C) \to 2$ that verifies,
for every $\varphi$, $\psi \in L(C)$:

\noindent ${\bf (1)}$ If $v(\varphi)$ = $0$, then $v(\n \varphi)$ = $1$.

\noindent ${\bf (2.n)}$ If $v(\n^{n} \varphi)$ = $1$, then $v(\n^{n+1}\varphi)$ = $0$.

\noindent ${\bf (3)}$ If $v(\varphi \supset \psi)$ = $1$, then $v(\n(\varphi \supset \psi))$ = $0$.

\noindent ${\bf (4)}$ $v(\varphi \supset \psi)$ = $1$ if and only if $v(\varphi)$ = $0$ or $v(\psi)$ = $1$. 

\noindent The set of all the $Ciu^n$-bivaluations shall be denoted by ${\overline{S}}_n$, thereby defining the relation $\models_{{\overline{S}}_n}$, according Definition \ref{seman-bival}. 
Every logic $Ciu^n$:=$(L(C),\models_{{\overline{S}}_n})$ will henceforth be referred to, for short, as a ``$Ciu^n$-logic''. The family of all the $Ciu^n$-logis will be denoted by ${\bf Ciu^n}$, as we said above.
}
\end{defi}
%
%

\begin{obss}\label{ciu-0}\rm{With respect to the definitions above:

\

\noindent ${\bf (a)}$ The conditions ${\bf (1)}$, ${\bf (2.n)}$ and ${\bf (3)}$ that originally appear in \cite{ciu:20} are the following:

\noindent ${
(1)}$ If $v(\n \varphi)$ = $0$, then $v(\varphi)$ = $1$

\noindent $(2.$n$)$ If $v(\n^{n+1} \varphi)=1$, then $v(\n^n\varphi)$ = $0$.

\noindent ${
(3)}$ If $v(\n(\varphi \supset \psi))$ = $1$, then $v(\varphi \supset \psi)$ = $0$.

\noindent Now, since the image of every bivaluation $v$ belongs to $2$ = $\{0,1\}$, these conditions are equivalent to those given in Definition \ref{ciun-bivaluaciones}. In fact, we shall use the notation given in such definition, because it will be more appropriate for the work to be developed later on.

\noindent ${\bf (b)}$ J. Ciuciura considers only $n \geq 1$. We 
included the case $n$ = $0$ here, thus identifying classical logic $CL$ with $Ciu^0$. In this case, the bivaluations of $Ciu^0$ simply become the standard matrix valuations (i.e. homomorphisms) of $CL$.

\noindent ${\bf (c)}$ In addition, it can be proved that $Ciu^1$ is just Sette's $P^1$ logic, the three-valued paraconsistent logic defined in \cite{set:73} (presented in a different form).

\noindent ${\bf (d)}$ For all $n$, $m \in \omega$, $m < n$ implies ${\overline{S}}_n \subsetneq {\overline{S}}_m$. It follows that every $Ciu^n$-logic is distinct from every other, as we have already said.
}
\end{obss}

Obviously, propositional logics can be defined using other semantic means that are not based on bivaluations. For example, they can be defined using logical matrices. Let us recall the essential points in relation to this (focusing exclusively on the matrices related to the language $L(C)$, already defined):

\begin{defi}\label{matrices-gral}\rm{A {\it$C$-matrix} is a pair $M$ = $({\bf A}, D)$, where ${\bf A}$ is an algebra similar to the algebra ${\bf L(C)}$ = $(L(C),C)$, and $D \su A$ (being $A$ the support of ${\bf A}$). The {\it cardinality of $M$} is, simply, the cardinality of  $A$.}
\end{defi}

The above definition makes sense because ${\bf L(C)}$ is, in fact, an abstract algebra, since the connectives $\n$ and $\supset$ of $C$ are identified as operations between formulas. The operations of any $C$-matrix $M$ will also be denoted by $\supset$ and $\n$, to avoid excessive notation. Anyway, these operations will be indexed where necessary. Let us now recall the way in which every $C$-matrix $M$ defines a consequence relation in $L(C)$:

\begin{defi}\label{cons-matricial}\rm{Given a  $C$-matrix $M$ = $({\bf A},D)$, the consequence relation
$\models_M\su\p(L(C)) \times L(C)$ is defined as follows:
$\Gamma \models_M \varphi$ if and only if, for every 
{\it $M$-valuation} (i.e., every homomorphism $w: L(C) \to A$) such that
$w(\Gamma) \su D$, it holds that $w(\varphi) \in D$.}
\end{defi}

Since ${\bf L(C)}$ is an absolutely free algebra, every valuation $w$ of $M$ is uniquely determined by the values $w(\alpha)$, considering all the formulas
$\alpha \in \V$. From this, the $M$-valuation often will be simply denoted as maps $w: \V \to A$. 

Recall here that, for every $C$-matrix $M$, the pair $(L(C),\models_M)$ is also a propositional logic. Moreover, every matrix logic $(L(C), \models_M)$ also satisfies $(Str)$; and, if the support of $M$ is a finite set, then $(L(C), \models_M)$ satisfies $(Fin)$
(see \cite{fon:16}, again).
%
%
%

As far as we know, it is still an open (and very interesting) problem to determine whether the logics of the hierarchy ${\bf Ciu^n}$ can be characterized by finite matrices.
For the moment,
we only know that $Ciu^0$ (= $CL$) and $Ciu^1$ (= $P^1$) satisfy this property, of course. At this point, as we have mentioned previously, we have defined a slight (but essential) variant of the
$Ciu^n$-logics, which are also defined by bivaluations, but which can additionally be expressed using finite matrices: the logics of the  hierarchy ${\bf FiC^n}$, formally defined below. First of all, let us define the logics of such hierachy by means of bivaluations:

\begin{defi}
\label{ficn-logicas}
\rm{Let $n\in\omega$. A {\it $FiC^n$-bivaluation} is any map
$v: L(C) \to \{0,1\}$ that verify the following conditions, for $\varphi$, $\psi \in L(C)$:

\noindent ${\bf (1)}$ If $v(\n \varphi)$ = $0$, then $v(\varphi)$ = $1$.

\noindent ${\bf (2.n)}$ If $v(\n^{n} \varphi)$ = $1$, then $v(\n^{n+1}\varphi)$ = $0$.

\noindent ${\bf (3.n)}$ If $v(\n^{k}(\varphi \supset \psi))$ = $1$, then $v(\n^{k+1}(\varphi \supset \psi))$ = $0$, for every $0 \leq k \leq n$.

\noindent ${\bf (4)}$ $v(\varphi \supset \psi)$ = $1$ if and only if $v(\varphi)$ = $0$ or $v(\psi)$ = $1$. 

\noindent In this case, the set of the $FiC^n$-bivaluations will be denoted by $S_n$, defining the relation $\models_{S_n}$, as we established previously.
Also, each logic $FiC^n$ is defined as the pair $FiC^n$ := $(L(C),\models_{S_n})$, and the family of all logics of the form $FiC^n$ ($FiC^n$-{\it logics}, for short) will be denoted by ${\bf FiC^n}$.
}
\end{defi}

%
%
%
%
%

$FiC^n$-logics are defined from the $Ciu^n$-logics simply by replacing condition ${\bf (3)}$ in Definition \ref{ciun-bivaluaciones} with $n$ new requirements, expressed by the general condition ${\bf (3.n)}$ given above. Below are some results that relate these two semantics.

\begin{prop}\label{ciun-fcin-distintas}\rm{Consider $n \in \omega$. Then:
\begin{itemize}
    \item [(a)] If $n$ = $0$ or $n$ = $1$, then $S_n$ = ${{\overline{S}}_n}$ (and so, $FiC^{\, 0}$ = $Ciu^{\, 0}$ = $CL$ and $FiC^{\, 1}$ = $Ciu^{\, 1}$ = $P^{1}$).
    \item [(b)] If $n \geq 2$ then $S_n$ is strictly included in ${{\overline{S}_n}}$, and therefore 
$\models_{{\overline{S}}_n}\varphi$ implies $\models_{{{S}}_n}\varphi$. 
\end{itemize}
}
\end{prop}

Thus, the main difference between the hierachies ${\bf Ciu^n}$ and ${\bf FiC^n}$ lies in the behaviour of the $k$ negations when applied to implications and when $k < n$. In this sense, the $FiC^n$-logics are more ``stable'' (and therefore simpler) than the $Ciu^n$-logics.
This stability is related to the fact that the $FiC^n$-logics can be characterized by finite matrices, even though the number of truth values for each of these logics does not have a simple relationship (in the sense of ``linear'') with the number $n$. Indeed, this relationship can be associated with Fibonacci sequence, as we shall see.

Now, given that this relationship is connected (in a hidden way) to the axiomatics that will be defined later, and more clearly in the completeness proofs that will be presented, we summarize below the relationship between the  $FiC^n$-bivaluations and the $FiC^n$-matrices, which we will define below.

\begin{defi} \label{def-equivalentes-An}
\rm{Let us fix $n \in \omega$. The set $A_n$ is defined as follows:
\noindent

\noindent$
A_n$ = 
$\{\vec{a} = (a_0,\dots,a_n)\in 2^{n+1}:\textrm{$a_k = 0$ implies $a_{k+1} = 1$},
\textrm{for $0 \leq k \leq n-1$} \}$,

\noindent (if $a_k$ = $1$, there are no restrictions on the value $a_{k+1}$).

\noindent Also, we define $D_n$:=$\{\vec{a}=(a_0,\dots,a_{n})\in A_n: a_0 = 1\}$.
}
\end{defi}

Every set $A_n$ from the previous definition can be defined in an alternative manner, in such a way that it can be determined from the set $A_{n-1}$:

\begin{prop}\label{soportes-ciu-n-general}\rm{Every set $A_n \su 2^{n+1}$ can be defined (by recursion in $n \in \omega$) as follows:

 \noindent $-$ $A_0$ := $\{0,1\}$ (= $2$).

\noindent $-$ $A_{n}$ is defined from $A_{n-1}$ in the following way: 

$A_{n}$ := $\{\vec{a} \in 2^{n+1}: \vec{a} \textrm{ verifies condition $\diamond$}\}$. 

\noindent Here, condition $\diamond$ is:
$\vec{a}$ = $(a_0,\dots, a_{n-1},a_n)$ verifies $\diamond$ if and only if:

\noindent $(\diamond{.}1)$ $(a_0,\dots, a_{n-1}) \in A_{n-1}$

\noindent $(\diamond{.}2)$ If $a_{n-1}$ = $0$, then $a_{n}$ = $1$

\noindent  (There are not restrictions for $a_{n}$ if $a_{n-1}$ = $1$, as we said before).
}
\end{prop}

\begin{obs}\label{valores-clasicos}
\rm{
We anticipate here that each set $A_n$ is the set of truth-values of each matrix $M_n$, which we will be defined soon. Note that there are, for every $n \in \omega$, two special $(n+1)$-tuples that belong to $A_n$:
$F_0^n$:=$(0,a_1,\dots,a_n)$ and $T_0^n$:=$(1,a_1,\dots,a_n)$. They verify an adittional property: $a_k$ = $- a_{k-1}$, for $1\leq k \leq n$. These elements will be called the {\it classical truth-values} of the set $A_n$.
}
\end{obs}


\begin{exem}\label{ejemplos-conjuntos-an}
\rm{The sets $A_n$ (with $0\leq n \leq 3$) are displayed below:

\

\noindent $\bullet \ A_0$ = $\{0,1\}$ (note that they are the usual truth-values of $CL$); here, $|A_0|$ = $2$.

\noindent $\bullet \ A_1$ = $\{(0,1); (1,0); (1,1)\}$ (it can be shown that the elements of $A_1$ can be identified with the truth-values of $P^1$); 
in this case, $|A_1|$ = $3$.

\noindent $\bullet \ A_2$ = $\{(0,1,0); (0,1,1); (1,0,1); (1,1,0); (1,1,1)\}$; here, $|A_2|$ = $5$.

\noindent $\bullet \ A_3$ = $\{(0,1,0,1); (0,1,1,0); (0,1,1,1); (1,0,1,0); (1,0,1,1); (1,1,0,1);$ 

$(1,1,1,0); (1,1,1,1)\}$; note that $|A_3|$ = $8$.

}
\end{exem}

Note that the cardinalities of the sets $A_0,\dots, A_3$ in the previous example are related to the well-known Fibonacci sequence. To clarify this relationship, let us formalize that sequence:

\begin{defi}\label{fibo-defi}\rm{Consider the set $\mathbb{N}=\{1,2,3,\dots\}$. The {\it (standard)
 Fibonacci sequence} is given by the map $fb: \mathbb{N} \to \mathbb{N}$, defined by recursion as usual:
$fb(1)$ = $1$; $fb(2)$ = $1$; for $k \geq 3$, $fb(k)$ = $fb(k-1) + fb(k-2)$. The first terms of this sequence are: 
\bc $1$, $1$, $2$, $3$, $5$, $8$, $13, \dots$ \ec
}
\end{defi}

Fibonacci sequence can be defined by means of its  {\it binary expansion}, which can be developed as follows  (adapting the approach of \cite{lot:02}):

\begin{defi}\label{binaria-fibonacci}\rm{ The {\it binary language} is the set $L_{Bin}$ of all the finite words determined by  the set $2=\{0,1\}$ (which, therefore, can be understood as the {\it alphabet} that generates $L_{Bin}$). The {\it substitution} $\sigma$ is the map $\sigma: 2 \to L_{Bin}$, defined as follows: 
 $\sigma(0)$ = $1$; $\sigma(1)$ = $0 1$. The map $\sigma$ is extended to every word 
$a_1 a_2 \dots a_n \in L_{Bin}$ by means of the this concatenation: $\sigma (a_1, \dots, a_n)$:= $\sigma(a_1)\dots\sigma(a_n)$. In this context, the expression ``$\sigma(a_1)\dots\sigma(a_n)$'' means ``$\sigma(a_1)$ concatenated with $\sigma(a_2)$ concatenated with $\dots$ with $\sigma(a_n)$''.  The   
{\it Fibonacci binary expansion} is the map  $W: \mathbb{N} \to L_{Bin}$, defined by recursion by  $W(1)$ := $0$; $W(k+1)$ := $\sigma(W(k))$. The value $W(n)$ is called {\it Fibonacci $n$-th expansion} (from the word $W(1)$ = $0$).
}
\end{defi}

Observe that the length of every word $W(n)$ is  $fb(n)$, cf. \cite{lot:02}. Besides, every word $W(n)$ can be identified with the sequence that ``collects'' all the final nodes of a tree $\mathbb{T}_n$ that displays all the $k$ expansions ($1 \leq k \leq n$). From this, the number of branches of $\mathbb{T}_n$ is, precisely, $fb(n)$, as the next example shows:

\begin{exem}\rm{Starting from the word $W(1)$ = $0$, every word $W(1)$ - $W(5)$ can be associated to a {\it level} of the tree $\mathbb{T}_5$ displayed in Figure 1 below
(with branches $b_j$, $1 \leq j \leq 5$ = $fb(5)$). The word $W(5)$ is obtained simply considering all the final nodes of $\mathbb{T}_5$, as we said.}

\tiny
$$\xymatrix{
W(1)& & & & 0 \ar@_{-}[d] & & & & \\
W(2) & & & & 1 \ar@_{-}[drr] \ar@_{-}[lld] & & & &  \\
W(3) & & 0\ar@_{-}[d]&  & & & 1  \ar@_{-}[dr] \ar@_{-}[ld] &  \\
W(4) & & 1 \ar@_{-}[dr] \ar@_{-}[ld] &  &  & 0 \ar@_{-}[d] &  & 1 \ar@_{-}[dr] \ar@_{-}[ld] \\
W(5) & 0 &  & 1 &  & 1 & 0 & & 1 \\
& b_1 & & b_2 & & b_3 & b_4 & & b_5\\
}
$$
\normalsize
\begin{center} \small{\bf Figure 1: The tree $\mathbb{T}_5$ and the words $W(1) \dots W(5)$} \end{center}
\end{exem}

\normalsize


In addition, note this fact: for every $n \in \omega$, if we consider the tree $\mathbb{T}_{n+3}$, we have that every branch $b_j$ ($1\leq j \leq fb(n+3)$) can be expressed as a  $n+3$-tuple $b_j$ = $(0,1,a_0^j,a_1^j,\dots,a_n^j)$ which verifies this property: $a_k^j$ = $0$ implies $a_{k+1}^j$ = $1$ 
(for $0 \leq k \leq n-1$). Moreover, since the two first components of every branches are the same, every branch can be codified (in a simplified way) as an $(n+1)$-tuple $b_j$ = $(a_0^j,a_1^j,\dots,a_n^j)$. That is, $b_j$ can be understood as an element of $A_n$. Therefore, the cardinality $A_n$ is just the number of branches of the tree $\mathbb{T}_{n+3}$. From all these comments, $|A_n|$ = $fb(n+3)$. This result justifies the cardinality obtained in the Example
\ref{ejemplos-conjuntos-an}. In addition, note that $|D_n|$ = $fb(n+2)$ (this can be justified in a similar way to the previous discussion). 

\

Note in addition that, from the point of view of the $FiC^n$-logics, the relationship between Fibonacci binary expansion and the behaviour and the negation of a given formula is quite natural.  Indeed, in all the $FiC^n$-logics (as in other paraconsistent logics), the next idea is considered valid:

\noindent $\bullet$ If a formula $\varphi$ is false (in a certain sense, previously agreed), then $\n \varphi$ it true. This can be codified as: 

$0 \longrightarrow 1$

\noindent $\bullet$ On the other hand, if $\varphi$ it true, then $\n \varphi$  can be false or true. This fact can be expressed as follows:

$1 \longrightarrow 0\,1$

These codifications are, precisely, the expressions that appear in Fibonacci expansion, as the tree $\mathbb{T}_n$ grows.

\

We remark here that  this intuitive idea can be applied to different paraconsistent logics. For instance, it is the underlying motivation that appears in \cite{dac:alv:77}, in a certain sense. Anyway, it is additionally necessary to express (using the $k$-tuples indicated above) the behavior of {\it the functions associated to} the involved connectives. In the case of $FiC^n$-logics, a convenient way to define such truth-functions (for 
$\n$ and $\supset$) is developed below. Recall here that $-$ and $\rightarrow$ are the usual Boolean operations defined in $2$ = $\{0,1\}$:

\begin{defi}\label{matrices-ciu-n-general}\rm{For every $n \in \omega$, we define the $C$-matrix $M_n$:= $({\bf A_n},D_{n})$, where $A_n$ (the support of 
${\bf A_n}$) and $D_n$ are given cf. Definition \ref{def-equivalentes-An}, and the operations in $M_n$ are defined as follows (for every $\vec{a}$ = $(a_0,\dots,a_n)$, 
$\vec{b}$ = $(b_0,\dots, b_n) \in A_n$):

\noindent $(a)$ $\n \vec{a}$:= $(a_1,a_2,\dots,a_n, - a_n)$. In the case of $A_0$ this operation must be understood in this way: $\n \vec{a}$ = $\n(a_0)$ := $-a_0$.

\noindent $(b)$ $\vec{a} \supset \vec{b}$ := $\vec{z}$ = $(z_0,\dots,z_n)$, where: 
$z_0$ = $a_0 \rar b_0$; $z_{k}$:= $-z_{k-1}$, for every $1 \leq k \leq n$.
%
}
\end{defi}

\begin{exem}\label{ejemplos-matrices-m-n}
\rm{We will indicate the behavior of the matrices $M_n$ = $({\bf A_n},D_n)$ for $0 \leq n \leq 3$. In all these examples, the support set of every algebra ${\bf A_n}$ is the set $A_n$ already indicated in Example \ref{ejemplos-conjuntos-an}.

\noindent $\bullet$ When  $n$ = $0$ we have $A_0$ = $\{0,1\}$; $D_0$ = $\{1\}$; $\n \vec{x}$  = $\n (x_0)$=$- x_0$ and $\vec{x} \supset \vec{y}$ = $x_0 \to y_0$. Thus, $M_0$ = $({\bf A_0}, \{1\})$, the standard matrix that defines $CL$, the Classical Logic.

\noindent $\bullet$ If $n$ = $1$, then $M_1$ = $({\bf A_1}, D_1)$, with, $D_1$ = $\{(1,0); (1,1)\}$. 

\noindent $\bullet$ If $n$ = $2$, then then $M_2$ = $({\bf A_2}, D_2)$, with $D_2$ = $\{(1,0,1); (1,1,0); (1,1,1)\}$

\noindent $\bullet$ If $n$ = $3$, then $M_3$ = $({\bf A_3}, D_3)$. In addition,

\noindent $D_3$ = $\{(1,0,1,0); (1,0,1,1); (1,1,0,1); (1,1,1,0); (1,1,1,1)\}$.

\

Now, the operations $\n$ and $\supset$ for the algebras ${\bf A_1}$ and ${\bf A_2}$ are displayed in Figure 2 and Figure 3 below. We omit the description of the operations for the algebra ${\bf A_3}$, but they can be easily obtained.}
\end{exem}

\bc
$\begin{array}{|c|c c c|} \hline
 & (0,1) & (1,0) & (1,1)\\ \hline
\n & (1,0) & (0,1) & (1,0)\\
\hline
\end{array}
$

\

\

$\begin{array}{|c|c  c c|} \hline
\supset &  (0,1) & (1,0) & (1,1)\\ \hline
(0,1) & (1,0) & (1,0) & (1,0)\\
(1,0) & (0,1) & (1,0) & (1,0))\\
(1,1) & (0,1) & (1,0) & (1,0)\\
\hline
\end{array}
$

\

\small{\bf Figure 2: Truth-table for the operations of ${\bf A_1}$}
\ec

\

\bc
$\begin{array}{|c|c c c c c|} \hline
 & (0,1,0) & (0,1,1) & (1,0,1) & (1,1,0) & (1,1,1)\\ \hline
\n & (1,0,1) & (1,1,0) & (0,1,0) & (1,0,1) & (1,1,0)\\
\hline
\end{array}
$

\

\

$\begin{array}{|c|c c c c c|} \hline
\supset & (0,1,0) & (0,1,1) & (1,0,1) & (1,1,0) & (1,1,1)\\ \hline
(0,1,0) & (1,0,1) & (1,0,1) & (1,0,1) & (1,0,1) & (1,0,1)\\
(0,1,1) & (1,0,1) & (1,0,1) & (1,0,1) & (1,0,1) & (1,0,1)\\
(1,0,1) & (0,1,0) & (0,1,0) & (1,0,1) & (1,0,1) & (1,0,1)\\
(1,1,0) & (0,1,0) & (0,1,0) & (1,0,1) & (1,0,1) & (1,0,1)\\
(1,1,1) & (0,1,0) & (0,1,0) & (1,0,1) & (1,0,1) & (1,0,1)\\
\hline
\end{array}
$

\

\small{\bf Figure 3: Truth-table for the operations of ${\bf A_2}$}
\ec

The previous examples will motivate later the general definition  of the axiomatics $AX_n$, adequate to every $FiC^n$-logic.


\

From Definition \ref{matrices-ciu-n-general} above, all the usual notions concerning matrix logics can be applied, taking into account  Definition \ref{cons-matricial}. In the sequel we will indicate some properties referred to $M_n$-valuations, $M_n$-tautologies and, more generally, to the relation $\models_{M_n}$. All these properties will be useful later.

\begin{obs}\label{repetidos-finales-atomica}\rm{Note first that, for every $\varphi \in L(C)$, for every $n\geq 1$, and for every  $M_n$-valuation $w: \V \to A_n$, it is verified the following: if $w(\varphi)$ = $(a_0,\dots,a_{n-1},a_n)$ and $a_{n-1}$ = $a_n$ (= $1$), then $\varphi \in \V$. In fact, if $\varphi$ =  $\n \psi$
, Definition \ref{matrices-ciu-n-general} establishes that $w(\varphi)$ =
$(a_0,\dots,a_{n-1}, a_n)$ with $a_n$ = $- a_{n-1}$. When $\varphi$ = $\psi \supset \theta$ the reasoning is similar.
}
\end{obs}

\begin{prop}\label{tauto-no-es-atomica-1}
\rm{Consider $n \in \omega$, fixed. If $\varphi=\n^t\alpha$ with $\alpha\in\V$, $t\in \omega$, then $\not\models_{M_n}\varphi$. That is, there is a $M_n$-valuation $w$ such that $w(\n^t(\alpha)) \notin D_n$.
}
\end{prop}

\dm
It is possible to define $w:\V \to A_n$ such that $w(\n^t\alpha)\notin D_n$. Indeed: if $t$ is even, we define $w(\alpha)$:=$F_0^n$. On the other hand, if $t$ is odd, $w(\alpha)$:= $T_0^n$ (recall here Remark \ref{valores-clasicos}). In both cases, $w(\n^t \alpha)$ = $F_0^n \notin D_n$. \hfill $\Box$


\begin{coro}\label{tauto-no-es-atomica-2}
\rm{
For every $n \in \omega$, $\models_{M_n}\varphi$ implies that $\varphi$ = $\n^t(\psi \supset \theta)$ with $t \in \omega$. This implies that, for every $M_n$-valuation $w$, $w(\varphi)$ = $(1,0,\dots)$=$T_0^n$.
}
\end{coro}

We conclude this section with the following remark: as we were already said, the relations $\models_{S_n}$ 
and $\models_{M_n}$ coincide. In the sequel we will give a short sketch of the proof of this result, motivated by two reasons: first, the general Kalm\'ar-style completeness proof to be developed in the next sections is based on the matrix presentation of the $FiC^n$-logics. The other reason is that this presentation can be used as a bridge that allows us to relate the axiomatics proposed in Section \ref{seccion-correccion-completitud} to the Semantics of Bivaluations 
$\models_{S_n}$. This 
is indebted to the fact that every bivaluation $v$ determines a matrix valuation $w_v$ and, reciprocally, every matrix valuation $w$ determines a bivaluation $v_w$, in a natural way, as we will see in the next results.

\begin{lema}\label{v-determina-wv}
\rm{For every $S_n$-bivaluation $v:L(C) \to \{0,1\}$ there is an $M_n$-valuation $w_v:L(C) \to A_n$ such that it holds $(\star)$: for every $\varphi \in L(C)$, $v(\varphi)$ = $1$ if and only if $w_v(\varphi)\in D_n$.}
\end{lema}

\dm 
Given $v:L(C)\to 2$, $v \in S_n$, the $FiC^n$-valuation $w_v:L(C) \to A_n$ is defined as follows: 
$w_v(\alpha)$ := $(a_{0}^{\alpha}, a_{1}^{\alpha}, ... , a_{n}^{\alpha})$:= $(v(\alpha), v(\n \alpha), ... ,v(\n^{n}\alpha))$, for every $\alpha \in \V$. This map is extended homomorphically to the set $L(C)$.
From this, it can be proved that $(\star)$ is valid. \hfill $\Box$
%

\

Reciprocally:

\begin{lema}\label{w-determina-vw}
\rm{For every $M_n$-valuation $w:L(C) \to A_n$ exists an $S_n$ bivaluation $v_w: L(C) \to \{0,1\}$ such that, for every $\varphi \in L(C)$, it holds 
$(\star \star)$: $w(\varphi)\in D_n$  if and only if $v_w(\varphi)$ = $1$.}
\end{lema}

\dm First of all, consider the set $K_n^{\ast}$:= $\{\varphi \in L(C): \varphi = \n^k \alpha$, $\alpha \in \V$, $0 \leq k < n\}$. Now, given $w:L(C)\to A_n$ we define $v_{w}:L(C)\to 2$ as follows: if $\varphi \in L(C)$ and $w(\varphi)=(a_{0}^{\varphi}, a_{1}^{\varphi}, ...,a_{n}^{\varphi})$, then:
\\
\noindent $-$ If $\varphi\in\mathcal{V}$, then $v_{w}(\varphi)$:=$a_{0}^{\varphi}$. 
\\
\noindent  $-$ If $\varphi$ = $\n \psi$, then:

If $\psi$ = $\n^k \alpha$, with $\alpha \in \V$, $0 \leq k < n$, then
$v_w(\varphi)$ := $a_{k+1}^{\alpha}$. 

If $\psi \notin K_n^{\ast}$, then $v_w(\varphi)$:= $- v_w(\psi)$.
\\
\noindent $-$ If $\varphi$= $\psi\supset\theta$ then $v_w(\varphi)=v_w(\psi)\to v_w(\theta)$.

\noindent From this definition, $(\star \star)$ can be demonstrated. \hfill $\Box$

\

We emphasize here that the previous definitions are very natural in the context of the semantics involved. Moreover, they allow us to prove:

\begin{teor}\label{EQ}\rm{Consider $n \in \omega$, fixed. For every $\Gamma \cup \{\varphi\}\su L(C)$, it holds that $\Gamma \models_{S_n}\varphi$ if and only if 
$\Gamma \models_{M_n}\varphi$. Thus, $(L(C),\models_{S_n})$ = $(L(C),\models_{M_n})$.}
\end{teor}
%
%
%
%
%

From this, every $FiC^n$-logic can be understood, without risk of confusion, as being the pair $FiC^n$= $(L(C),\models_{M_n})$ or the pair $FiC^n$ = $(L(C),
\models_{S_n})$. Anyway, we will use mainly the matrix approach (with the exception of Section \ref{completitud-para-bival}, as we shall see).

\section{General Axiomatics for the $FiC^n$-logics}\label{seccion-correccion-completitud}

With the aim of giving a general axiomatics for all the logics of the hierarchy ${\bf FiC^n}$, it is convenient to define some secondary connectives. The underlying idea behind this decision is that such connectives behave in a similar way to the {\it classical ones} (this is because the implication $\supset$ does so, in all the $FiC^n$-logics). There is no any additional motivation for the next definitions, besides the abbreviation of very long formulas of 
$L(C)$. These new connectives/abbreviations are based on a similar treatment given to other family of logics: the hierarchy ${\bf I^n P^k}$ (see \cite{fer:con:03}, \cite{ram:fer:09} and, for an axiomatic approach, \cite{fer:23}), which it is also related to ${\bf FiC^n}$ and to ${\bf Ciu^n}$.

\begin{defi} \label{conectivos} \rm{Given $\varphi, \psi\in L(C)$, we define the next secondary connectives:}

\

\noindent $\copyright\varphi:=(\varphi\supset\varphi)\supset\varphi$,

\vspace{0.2cm}

\noindent $\sim\varphi:=\n(\copyright\varphi)$,

\vspace{0.2cm}

\noindent $\varphi\vee\psi:=\sim\varphi\supset\psi$,

\vspace{0.2cm}

\noindent $\varphi\wedge\psi:=\sim(\varphi\supset\sim\psi)$. 

\end{defi}

The definition of $\copyright\varphi$ is motivated by the following idea: in every matrix $M_n$, this connective transforms every truth-value $w(\varphi)$ in a ``classical truth-value'', cf. Remark \ref{valores-clasicos} (note here that, for every $\varphi \in L(C)$, $w(\varphi)\in D_n$ implies $w(\copyright \varphi) $=$T_0^n$; in a similar way, $w(\varphi)\in A_n \setminus D_n$ implies $w(\copyright \varphi) $= $F_0^n$). From this, the {\it strong negation} $\sim$ behaves, in its semantics aspect, as the classical negation. The same property hold for $\vee$  and for $\wedge$, too. In this sense, note that
$\copyright\varphi\supset\copyright\psi$, $\copyright\varphi\supset\psi$, $\varphi\supset\copyright\psi$ and $\varphi\supset\psi$ share the same truth-table.

\begin{obs}\label{disy-conj-clasicas}
\rm{The connectives $\vee$ and $\wedge$ are defined as an adaptation of the similar connectives for classical logic $CL$, in which is used $\n$ instead of $\sim$. These ``classical'' connectives will be denoted by $\vee_{CL}$ and $\wedge_{CL}$ here, and are formally defined as follows:

$\varphi \vee_{CL} \psi$: = $\n \varphi \supset \psi$.

$\varphi \wedge_{CL}\psi$: = $\n (\varphi \supset \n \psi)$.

We will see, later on, some results relating $\vee$ (resp., $\wedge$) to $\vee_{CL}$ (resp., $\wedge_{CL}$).
}
\end{obs}

On the other hand, we will need the well-known ``good-behavior operator'' (w.r.t. weak negation $\n$), widely used in da Costa{'s} logics, for instance.

\begin{defi} \label{buencomp} \rm{We define $\varphi^{\circ}:=\n(\varphi\wedge\n\varphi)$
}
\end{defi}
%
%
%
%
%

\noindent For the sake of brevity, we use the next conventions: $\neg\,(\varphi^\circ)$ will be often denoted as $\neg\,\varphi^\circ$. In a similar way,
$\n \, (\copyright \varphi)$ will be usually denoted as $\n \, \copyright \varphi$.

\begin{defi} \label{axiomatica} \rm{Given $n \in\omega$ fixed, we define the Hilbert-Style axiomatics $AX_n$, constituted by the following axiom schemas: 

\

\noindent $
\begin{array}{rl}\vspace{-0.2cm}
    \textrm{(A1)} & {\varphi\supset(\psi\supset\varphi)}\\\\\vspace{-0.2cm}
    \textrm{(A2)} & {(\varphi\supset(\psi\supset\theta))\supset((\varphi\supset\psi)\supset(\psi\supset\theta))}\\\\\vspace{-0.2cm}
  \textrm{(A3)} &{\psi^\circ\supset[(\n\varphi\supset\n\psi)\supset((\n\varphi\supset\psi)\supset\varphi)]}\\\\\vspace{-0.2cm}
  \textrm{(A4)} &{\psi^\circ\supset[(\varphi\supset\n\psi)\supset((\varphi\supset\psi)\supset\n\varphi)]}\\\\\vspace{-0.2cm}
    \textrm{(A5)} & \varphi^\circ\supset(\varphi\supset(\n\varphi)^\circ)\\\\\vspace{-0.2cm}
   \textrm{(A6)} & {\varphi^\circ\supset(\varphi\supset\n\n\varphi)}\\\\\vspace{-0.2cm}
    \textrm{(A7)} & {\psi^\circ\supset[\varphi\supset(\n\psi\supset \n(\varphi\supset\psi))]}\\\\\vspace{-0.2cm}
    \textrm{(A8)} & {(\n\varphi)^\circ\supset(\n^2\varphi\supset\varphi^\circ)}\\\\\vspace{-0.2cm}
    \textrm{(A9.n)} & {(\n^n\varphi)^\circ}\\\\\vspace{-0.2cm} 
   \textrm{(A10.0)} & {(\varphi\supset\psi)^\circ}\\\\\vspace{-0.2cm} 
    \textrm{(A10.1)} & {(\n(\varphi\supset\psi))^\circ}\\\\\vspace{-0.2cm}
    \textrm{(A10.2)} & {(\n^2(\varphi\supset\psi))^\circ}\\\\\vspace{-0.2cm}
  \vdots & \\\\\vspace{-0.2cm}
  \textrm{(A10.n-1)} & {(\n^{n-1}(\varphi\supset\psi))^\circ}\\\\\vspace{-0.2cm} 
\end{array}
$
\noindent The unique Inference Rule in $AX_n$ is Modus Ponens (MP): $\displaystyle\frac{\varphi, \varphi\supset\psi}{\psi}$
}
\end{defi}

\
%
%
%

The set of axioms of $AX_n$ does not have a fixed cardinality, because of the sequence (A10.0),$\dots$,(A10.n-1). Besides that, there is just one axiom schema indicated by (A9.n), but its structure varies, according to the number $n$. By the way, in $FiC^0$ (= $CL$) the axioms $(A10.0) \dots (A10.n-1)$ are not applied (because $(A9.0)$ establishes that every formula of $L(C)$ is well-behaved). 


From the definition above, the well-known notions of formal proof (with or without premises), formal theorem (often called $FiC^n$-theorem in this paper), and so on, are the usual ones. Thus, $AX_n$ determines the relation $\vdash_{FiC^n} \su \mathcal{P}(L(C))\times L(C)$ in the standard way.
From this, $(L(C),\vdash_{FiC^n})$ is a logic which is, in addition, standard (that is, structural and finitary).

\begin{teor} \label{correccion}\rm{[General Soundness] For every $n \in \omega$ and every $\varphi \in L(C)$, $\vdash_{FiC^n}\varphi$ implies $\models_{M_n}\varphi$.}
\end{teor}

\dm It can be proved that, if $\varphi$ is an axiom of $AX_n$, then $\models_{M_n}\varphi$. Let us analyze (A8), for instance: take any $M_n$-valuation $w$ such that $w((\n \varphi)^{\circ})\in D_n$. In this specific case, $w((\n \varphi)^{\circ})$ = $T_0^n$ and so $w(\n \varphi \wedge \n^2 \varphi)$ = $F_0^n$. Thus, either $w(\n \varphi)$ = $F_0^n$ (and then $w(\varphi^{\circ})$ = $T_0^n$) or $w(\n^2 \varphi)$ = $F_0^n$. In both cases, $w(\n^2 \varphi \supset \varphi^{\circ})$ = $T_0^n$. The other axioms are analyzed in the same way.

In addition, it is easy to see that (MP) preserves the $M_n$-tautologies. From these facts, our claim is valid.
\hfill $\Box$

\

In the sequel we will demonstrate several properties about $AX_n$, which will be useful in the proof of general completeness for the $FiC^n$-logics.

\begin{obs} \label{rflex} \rm{By (A1), (A2) and (MP) it holds
$\vdash_{FiC^n}\varphi\supset\varphi$. Moreover:}
\end{obs}

\begin{teor} \label{DT} \rm{
 $\vdash_{FiC^n}$ verifies Deduction Theorem (DT). That is, 
\\
$\Gamma, \varphi\vdash_{FiC^n}\psi$ if and only if $\Gamma\vdash_{FiC^n}\varphi\supset\psi$.}
\end{teor}

\dm This is a standard result proved using axioms (A1) and (A2), and considering that the unique inference rule is (MP). See \cite{men:97}. \hfill $\Box$

\

\noindent Also from (A1) and (A2) some useful secondary Inference Rules can be obtained:

\begin{prop} \label{PTR} \rm{In every $FiC^n$-logic the following rules are valid:

\bc Perm: $\displaystyle\frac{\varphi\supset(\psi\supset\theta)}{\psi\supset(\varphi\supset\theta)}$\hspace{2cm}
Trans: $\displaystyle\frac{\varphi\supset\psi, \psi\supset\theta}{\varphi\supset\theta}$ \ec
%
%
%
} 
\end{prop} 

\begin{prop} \label{mezcla} \rm{For every $\varphi\in L(C)$, for every $n\in\omega$, it holds $\vdash_{FiC^n}(\copyright\varphi)^\circ$.}







\end{prop}

\dm 
\noindent Apply (A10.0) to $\copyright\varphi$ = $(\varphi\supset\varphi)\supset\varphi$. \hfill $\Box$ 

\begin{prop} \label{no se-1} \rm {If $\models_{FiC^n}\varphi$ then
$\vdash_{FiC^n}\varphi^\circ$.}
\end{prop}

\dm Proposition \ref{tauto-no-es-atomica-1}
implies that, if $\models_{M_n}\varphi$, then $\varphi$ 
 = $\n^t(\psi\supset\theta)$ with $t\geq 0$. From this:

\noindent $(a)$ If $0 \leq t \leq n-1$ then, by  (A.10.t), $\vdash_{FiC^n}\varphi^{\circ}$.

\noindent $(b)$ If $t \geq n$, then $\varphi$ = $\n^n (\n^{t - n} (\psi \supset \theta))$. Apply (A9.n) now. \hfill $\Box$

\begin{prop} \label{teoremas} \rm{The following formulas of $L(C)$ are $FiC^n$-theorems:

\begin{itemize}
    \item[(a)] $\varphi^\circ\supset((\n\psi\supset\n\varphi)\supset(\varphi\supset\psi))$, \hspace{0.7cm} (a') $\psi^\circ\supset((\varphi\supset\psi)\supset(\n\psi\supset\n\varphi))$, 
    \item [(b)] $(\sim\varphi\supset\sim\psi)\supset((\sim\varphi\supset\psi)\supset\varphi)$,
    \item[(c)] $\sim\varphi\supset\n\varphi$, 
    \item[(d)] $\varphi^\circ\supset(\n\varphi\supset\sim\varphi)$. 
\end{itemize}
}
\end{prop}

\dm We will present some schematic formal proofs (using $AX_n$) for the formulas above indicated. We will use DT without any clarifying mention. 
\



%
%
%


\newpage

For (a): $\vdash_{FiC^n}\varphi^\circ\supset((\n\psi\supset\n\varphi)\supset(\varphi\supset\psi))$

$
\begin{array}{rlr}\vspace{0.1cm}
\textrm{(1)} & \varphi^\circ & \textrm{[Hyp.]}\\ \vspace{0.1cm}
\textrm{(2)} & \n\psi\supset\n\varphi &\textrm{[Hyp.]}\\ \vspace{0.1cm}
\textrm{(3)} & \varphi & \textrm{[Hyp.]}\\ \vspace{0.1cm}
\textrm{(4)} & \varphi\supset(\n\psi\supset\varphi) & \textrm{[(A1)]}\\ \vspace{0.1cm} 
\textrm{(5)} & \n\psi\supset\varphi & \textrm{[(3),(4),(MP)]}\\ \vspace{0.1cm}
\textrm{(6)} & \varphi^\circ\supset[(\n\psi\supset\n\varphi)\supset((\n\psi\supset\varphi)\supset\psi)]  \ \ \ \ \ \ \ \ \ \ \ \ \ \ \ \ & \textrm{[(A3)}: \varphi / \psi; \psi / \varphi] \\ \vspace{0.1cm}
\textrm{(7)} & \psi & \textrm{[(1),(2),(5),(MP)]} 
\end{array}
$

\

\

For (a'): $\vdash_{FiC^n}\psi^\circ\supset((\varphi\supset\psi)\supset(\n\psi\supset\n\varphi))$

$
\begin{array}{rlr}
\textrm{(1)} & \psi^\circ & \textrm{[Hyp.]}\\ \vspace{0.1cm}
\textrm{(2)} & \varphi\supset\psi & \textrm{[Hyp.]} \\ \vspace{0.1cm}
\textrm{(3)} & \n\psi & \textrm{[Hyp.]}\\ \vspace{0.1cm}
\textrm{(4)} & \n\psi\supset(\varphi\supset\n\psi) & \textrm{[(A1)]} \\ \vspace{0.1cm}
\textrm{(5)} & \varphi\supset\n\psi & \textrm{[(3),(4),(MP)]}\\ \vspace{0.1cm}
\textrm{(6)} & \psi^\circ\supset[(\varphi\supset\n\psi)\supset((\varphi\supset\psi)\supset\n\varphi)] \ \ \ \ \ \ \ \ \ \ \ \ \ & \textrm{[(A4)]}\\ \vspace{0.1cm}
\textrm{(7)} & \n\varphi & \textrm{[(6),(1),(5),(2),(MP)]} \\ \vspace{0.1cm}
\end{array}
$

For (b): $\vdash_{FiC^n}(\sim\varphi\supset\sim\psi)\supset((\sim\varphi\supset\psi)\supset\varphi)$

$
\begin{array}{rlr}
\textrm{(1)} & \sim\varphi\supset\sim\psi & \textrm{[Hyp.]}\\ \vspace{0.1cm}
\textrm{(2)} & \sim\varphi\supset\psi & \textrm{[Hyp.]}\\ \vspace{0.1cm}
\textrm{(3)} & \psi\supset\copyright\psi & \textrm{[(a)]} \\ \vspace{0.1cm}
\textrm{(4)} & \sim\varphi\supset\copyright\psi & \textrm{[(2),(3),Trans.]} \\ \vspace{0.1cm}
\textrm{(5)} & (\sim\varphi\supset\sim\psi)\supset((\sim\varphi\supset\copyright\psi)\supset\copyright\varphi) \ \ \ \ \ \ \ \ \ \ \ \ \ \ \ \ & \textrm{[(c)]} \\ \vspace{0.1cm}
\textrm{(6)} & \copyright\varphi & \textrm{[(1),(4),(5),(MP)]} \\ \vspace{0.1cm}
\textrm{(7)} & \copyright\varphi\supset\varphi & \textrm{[(a')]} \\ \vspace{0.1cm}
\textrm{(8)} & \varphi & \textrm{[(6),(7),(MP)]} \\
\end{array}
$

\

\

For (c): $\vdash_{FiC^n}\sim\varphi\supset\n\varphi$

$
\begin{array}{rlr}
\textrm{(1)} & \varphi\supset\copyright\varphi & \textrm{[(a)]} \\ \vspace{0.1cm}
\textrm{(2)} & (\copyright\varphi)^\circ\supset((\varphi\supset\copyright\varphi)\supset(\n \copyright\varphi \supset\n\varphi)) \ \ \ \ \ \ \ \ \ \ \ \ \ \ & \textrm{[(b')]} \\ \vspace{0.1cm}
\textrm{(3)} & (\copyright\varphi)^\circ & \textrm{[Prop.\ref{mezcla}]} \\ \vspace{0.1cm}
\textrm{(4)} & \n\copyright\varphi \supset\n\varphi \ \textrm{(that is,} \sim \varphi \supset \n\varphi) & \textrm{[(1),(2),(3),(MP)]} \\
\end{array}
$

\

\

For (d): $\vdash_{FiC^n}\varphi^\circ\supset(\n\varphi\supset\sim\varphi)$ 

$
\begin{array}{rlr}
\textrm{(1)} & \varphi^\circ & \textrm{[Hyp.]} \\ \vspace{0.1cm}
\textrm{(2)} & \n\varphi & \textrm{[Hyp.]} \\ \vspace{0.1cm}
\textrm{(3)} & \varphi^\circ\supset[(\varphi\supset\varphi)\supset(\n\varphi\supset \n((\varphi\supset\varphi)\supset\varphi))] \ \ \ \ \ \ & \textrm{[(A7):]} \psi / \varphi; \varphi / \varphi \supset \varphi \\ \vspace{0.1cm}
\textrm{(4)} &(\varphi\supset\varphi)\supset(\n\varphi\supset(\n( \varphi\supset\varphi)\supset\varphi)) & \textrm{[(3),(1),(MP)]} \\ \vspace{0.1cm}
\textrm{(5)} & \n\varphi\supset \n((\varphi\supset\varphi)\supset\varphi) & \textrm{[(4),Rem.\ref{rflex},(MP)]} \\ \vspace{0.1cm}
\textrm{(6)} & \n((\varphi\supset\varphi)\supset\varphi) & \textrm{[(5),(2),(MP)]} \\ \vspace{0.1cm}
\textrm{(7)} & \n\copyright\varphi \ \textrm{(that is,} \sim\varphi) & \textrm{[(6),Def.\ref{conectivos}]}\\
\end{array}
$

\hfill $\Box$

\

The next three results will be useful 
because they will allow us to obtain  formal proofs in any $FiC^n$-logic, simply adapting them from CL (and replacing the connective $\n$ by  $\sim$). First of all, recall this well-known axiomatics for Classical Logic $CL$ (see \cite{men:97}):

\begin{prop}\label{axiomas-mendelson} 
\rm{The next axiomatics is sound and complete for Classical Logic $CL$, determining therefore the relation $\vdash_{CL}$. The only inference rule is MP and the  axiom schemas are:

(B1) = (A1) of Definition \ref{axiomatica}

(B2) = (A2) of Definition \ref{axiomatica}

(B3) = $(\n\varphi\supset \psi)\supset ((\n\varphi\supset\n\psi)\supset\varphi)$
}
\end{prop}

\begin{prop} \label{negacion} \rm {Let $\varphi$ in $L(C)$ such that $\vdash_{CL}\varphi$ and let $\varphi{'}\in L(C)$ obtained from $\varphi$ by replacing all ocurrences of $\n$ if $\varphi$ by ocurrences of $\sim$. It holds, for any $n \in \omega$, that  $\vdash_{FiC^n}\varphi{'}$.}
\end{prop}

\dm Note first that, from the definition of $\varphi{'}$,  it is verified:\\ 
\noindent $(a)$ If $\varphi\in\mathcal{V}$ then $\varphi{'}$ = $\varphi$.\\
\noindent $(b)$ If $\varphi$ is of the form $\psi\supset\theta$ then $\varphi{'}$ = $\psi{'}\supset \theta{'}$.\\
\noindent $(c)$ If $\varphi$ is of the form $\n\psi$ then $\varphi{'}$ = $\sim\psi{'}$. 

\noindent  With this in mind consider any formal proof (in the context of $CL$) to obtain $\vdash_{CL} \varphi$. That proof is just a sequence $\gamma_1,\dots,\gamma_r$ (= $\varphi$) of formulas, obtained by (B1), (B2) or (B3) indicated in Proposition \ref{axiomas-mendelson}. From it, and by induction on $r$, it  can be obtained a formal proof {\it in the context of $FiC^n$} of the form $\gamma_1',\dots,\gamma_r'$ = $\varphi{'}$. Apply here (a), (b) and (c), recalling  for this last case that 
$\vdash_{FiC^n} (\sim\varphi\supset\psi)\supset((\sim\varphi\supset\sim\psi)\supset\varphi)$, because Proposition \ref{teoremas}.b. \hfill $\Box$

\

From the previous result and the definition of the secondary connectives $\vee_{CL}$ and $\wedge_{CL}$ (see Remark \ref{disy-conj-clasicas}) we have:

\begin{coro} \label{conjdisy} \rm {Consider, for any $\varphi\in L(C)$, the formula $\varphi''\in L(C)$ obtained by replacing in $\varphi$ all the ocurrences of $\n$ (resp. $\vee_{CL}$, $\wedge_{CL}$) by ocurrences of $\sim$ (resp. $\vee$, $\wedge$).
It holds that $\vdash_{CL}\varphi$ implies $\vdash_{FiC^n}\varphi''$.}
\end{coro}

\dm Again, take a formal proof $\gamma_1,\dots, \gamma_r$ = $\varphi$ in $CL$, in which eventually appear some occurrences of $\n$, $\vee$ or $\wedge$. Since it holds that
$(\varphi \vee_{CL} \psi){'}$ = 
$\varphi{'} \vee \psi{'}$ and that $(\varphi \wedge_{CL} \psi){'}$ = 
$\varphi{'} \wedge \psi{'}$, then (applying Proposition \ref{negacion}) it can be obtained a formal proof in $FiC^n$ for $\varphi{''}$. \hfill $\Box$

\

\noindent For example: using the axiomatics for $CL$ given in Proposition \ref{axiomas-mendelson} it is possible to obtain, in the context of $CL$,  a formal proof that shows that $\vdash_{CL}\varphi\supset(\varphi\vee_{CL}\psi)$. Adapting that formal proof, we have 
$\vdash_{FiC^n}\varphi\supset(\varphi\vee\psi)$. With the same reasoning we get the conmutative laws for $\vee$ and for $\wedge$:
$\vdash_{FiC^n}\varphi \vee \psi \supset \psi \vee \varphi$ and $\vdash_{FiC^n}\varphi \wedge \psi \supset \psi \wedge \varphi$. We will use these results without explicit mention all along the rest of the paper.
The next result collects several cases of the corollary above that will be useful later.

\begin{coro} \label{teoremas1} \rm {The relation $\vdash_{FiC^n}$ verifies:
\begin{itemize}
    \item [(a)] $\vdash_{FiC^n}\varphi\supset(\varphi\vee\psi)$ \ ; \ $\vdash_{FiC^n}\psi\supset(\varphi\vee\psi)$ 
    \item[(b)] {$\vdash_{FiC^n}(\varphi\wedge\psi)\supset\varphi$ \ ; \ $\vdash_{FiC^n}(\varphi\wedge\psi)\supset\psi$} 
    \item[(c)] $\vdash_{FiC^n}(\varphi\supset\theta)\supset((\psi\supset\theta)\supset((\varphi\vee\psi)\supset\theta))$ 
    \item[(d)] {$\vdash_{FiC^n}\varphi\supset(\psi\supset(\varphi\wedge\psi))$}
    \item[(e)] {$\vdash_{FiC^n}\varphi\,\vee\hspace{-0.08cm}\sim\hspace{-0.08cm}\varphi$}
    \item[(f)] {$\vdash_{FiC^n}(\varphi\supset(\psi\supset\theta))\supset((\varphi\wedge\psi)\supset\theta)$} 
    \item[(g)] {$\vdash_{FiC^n}((\varphi\wedge\psi)\supset\theta)\supset(\varphi\supset(\psi\supset\theta))$} 
    \item[(h)] $\vdash_{FiC^n}(\varphi\supset\psi)\supset(\sim\psi\supset\sim\varphi)$
    \item[(i)] $\vdash_{FiC^n} \ \sim(\varphi\wedge\psi)\supset(\sim\varphi\vee\sim\psi)$ \item[(i{'})]  $\vdash_{FiC^n} \ (\sim\varphi\vee\sim\psi)\supset\sim(\varphi\wedge\psi)$
    \item[(j)]  $\vdash_{FiC^n} \ \sim(\varphi\vee\psi)\supset(\sim\varphi\wedge\sim\psi)$
    \item[(k)] $\vdash_{FiC^n} \ \sim\sim\varphi\supset\varphi$
    \item[(l)] {$\vdash_{FiC^n}(\varphi\supset\psi)\supset[(\theta\supset\gamma)\supset((\varphi\vee\theta)\supset(\psi\vee\gamma))]$} 
    \item[(m)] {$\vdash_{FiC^n}(\varphi\supset\psi)\supset(\sim\varphi\vee\psi)$} 
    \item [(n)] $\vdash_{FiC^n}(\varphi\vee(\psi\wedge\theta))\supset((\varphi\vee\psi)\wedge(\varphi\vee\theta))$
\end{itemize}
}
\end{coro}

From the result above we get (see (e)) that every $FiC^n$-logic validates the Excluded Middle Principle w.r.t. $\sim$. This principle is also valid when the weak negation $\n$ is considered:

\begin{prop} \label{tercerexcl} \rm{For any $\varphi,\psi\in L(C)$ it holds,
\begin{itemize}
    \item [(a)] $\vdash_{FiC^n}\varphi\vee\n\varphi$
    \item[(b)] {$\vdash_{FiC^n}(\varphi\supset\psi)\supset(\n\varphi\vee\psi)$} 
    \item[(c)] {$\vdash_{FiC^n}\varphi\vee\varphi^\circ$}
\end{itemize} }
\end{prop}

\dm

For (a): $\vdash_{FiC^n}\varphi\vee\n\varphi$

$
\begin{array}{rlr}\vspace{0.1cm}
\textrm{(1)}& \varphi\supset\varphi & \textrm{[Rem.\ref{rflex}]} \\\vspace{0.1cm}

\textrm{(2)}& \sim\varphi\supset\n\varphi &\textrm{[Prop.\ref{teoremas}.c]} \\\vspace{0.1cm}

\textrm{(3)}&(\varphi\supset\varphi)\supset[(\sim\varphi\supset\n\varphi)\supset((\varphi\vee\sim\varphi)\supset(\varphi\vee\n\varphi))] \ \ & \textrm{[Corol.\ref{teoremas1}.l]}\\\vspace{0.1cm}

\textrm{(4)}&(\varphi\vee\sim\varphi)\supset(\varphi\vee\n\varphi) &\textrm{ [(1),(2),(MP)]} \\\vspace{0.1cm}

\textrm{(5)}&\varphi\vee\sim\varphi & \textrm{[(1),(2),(MP)]}\\\vspace{0.1cm}

\textrm{(6)}& \varphi\vee\n\varphi & \textrm{[(3),(4),(MP)]}\\\vspace{0.1cm}
\end{array}
$

For (b): $\vdash_{FiC^n}(\varphi\supset\psi)\supset(\n\varphi\vee\psi)$

$
\begin{array}{rlr}\vspace{0.1cm}
\textrm{(1)}& \varphi\supset\psi & \textrm{[Hyp.]} \\\vspace{0.1cm}

\textrm{(2)}& \sim\varphi\vee\psi &\textrm{[Corol.\ref{teoremas1}.m]} \\\vspace{0.1cm}

\textrm{(3)}&(\sim\varphi\supset\n\varphi)\supset[(\psi\supset\psi)\supset((\sim\varphi\vee\psi)\supset(\n\varphi\vee\psi))] \ &\textrm{[Corol.\ref{teoremas1}.l]} \\\vspace{0.1cm}

\textrm{(4)}&\sim\varphi\supset\n\varphi &\textrm{[Prop.\ref{teoremas}.c]} \\\vspace{0.1cm}

\textrm{(5)}&\psi\supset\psi & \textrm{[Remark \ref{rflex}]}\\\vspace{0.1cm}

\textrm{(6)}& \n\varphi\vee\psi & \textrm{[(3),(4),(5),(2)]}\\\vspace{0.1cm}
\end{array}
$

For (c): $\vdash_{FiC^n}\varphi\vee\varphi^\circ$

$
\begin{array}{rlr}\vspace{0.1cm}
\textrm{(1)}&(\varphi\wedge\n\varphi)\supset\varphi  & \textrm{[Corol, \ref{teoremas1}.b]} \\\vspace{0.1cm}

\textrm{(2)}& \n(\varphi\wedge\n\varphi)\vee\varphi \ \ \ \ \ \ \ \ \ \ \ \ \ \ \ \ \ \ \ \ \ \ \ \ \ \ \ \ \ \ \ \ \ \ \ \ \ \ \ \ \ \ \ \ \ \ \ \ \ \ &\textrm{[(1), b)]} \\\vspace{0.1cm}

\textrm{(3)}&\varphi\vee\varphi^\circ& \textrm{[(2)]}\\
\end{array}
$

\hfill $\Box$

The following results will be very useful in the general version of the so-called ``Cleaning Lemma'' (see Section \ref{cap.introduccion}) for every $FiC^n$-logic:

\begin{prop} \label{paralimpieza} \rm{Let $\Delta\cup\{\varphi, \theta\}\subseteq L(C)$. 
\begin{itemize}
    \item[(a)] If $\Delta,\varphi\vdash_{FiC^n}\theta$ and $\Delta,\varphi^\circ,\n\varphi\vdash_{FiC^n}\theta$, then $\Delta\vdash_{FiC^n}\theta$.
    \item [(b)] If $\Delta,\varphi\vdash_{FiC^n}\theta$ and $\Delta,\n\varphi\vdash_{FiC^n}\theta$ then $\Delta\vdash_{FiC^n}\theta$.
    \end{itemize}
    }
    \end{prop}

\dm For (a): suppose $\Delta,\varphi\vdash_{FiC^n}\theta$ and $\Delta,\varphi^\circ,\n\varphi\vdash_{FiC^n}\theta$. By DT, $\Delta\vdash_{FiC^n}\varphi\supset\theta$ and  
$\Delta\vdash_{FiC^n}(\varphi^\circ\wedge\n\varphi)\supset\theta$, by  Corollary \ref{teoremas1}.f. From this and  
Corollary \ref{teoremas1}.c, it holds $\Delta\vdash_{FiC^n}(\varphi\vee(\varphi^\circ\wedge\n\varphi))\supset\theta$. So, by Corollary \ref{teoremas1}.n,
$\Delta\vdash_{FiC^n}(\varphi\vee\varphi^\circ)\wedge(\varphi\vee\n\varphi))\supset\theta$. Applying DT again we have $\Delta,\varphi\vee\varphi^\circ,\varphi\vee\n\varphi\vdash_{FiC^n}\theta$. Finally, by Propositions \ref{tercerexcl}.a and \ref{tercerexcl}.c, it holds $\Delta\vdash_{FiC^n}\theta$. The claim (b) is immediate from (a). 
\hfill $\Box$

\

\noindent Even when (b) 
is an immediate consequence from (a), we differentiate both results because it will be more convenient to consider them as independent facts, having in mind certain technical lemmas that we will see later on.

\begin{prop} \label{teoremas2} \rm {
For any $n \in \omega$, it holds that
$\vdash_{FiC^n}\varphi^\circ\supset(\n\varphi\supset(\varphi\supset\psi))$.

}
\end{prop}

\dm

$
\begin{array}{rlr}\vspace{0.1cm}
\textrm{(1)}&\varphi^\circ& \textrm{[Hyp.]} \\\vspace{0.1cm}

\textrm{(2)} & \n\varphi & \textrm{[Hyp.]} \\ \vspace{0.1cm}

\textrm{(3)}& \varphi^\circ\supset[(\n(\n\varphi\supset\psi)\supset\n\varphi)\supset(\varphi\supset(\n\varphi\supset\psi))] \ \ \ \ \ \  \ \ \ \ \ & \textrm{[Prop.\ref{teoremas}.a]}\\\vspace{0.1cm}

\textrm{(4)}&(\n(\n\varphi\supset\psi)\supset\n\varphi)\supset(\varphi\supset(\n\varphi\supset\psi)) &\textrm{[(1),(3),(MP)]}\\\vspace{0.1cm}

\textrm{(5)}&\n\varphi\supset(\n(\n\varphi\supset\psi)\supset\n\varphi)& \textrm{[(A1)]}\\\vspace{0.1cm}

\textrm{(6)}& \n(\n\varphi\supset\psi)\supset\n\varphi & \textrm{[(2),(5),(MP)]}\\\vspace{0.1cm}

\textrm{(7)}&\varphi\supset(\n\varphi\supset\psi) & \textrm{[(4),(6),(MP)]}\\\vspace{0.1cm}

\textrm{(8)}& \n\varphi\supset(\varphi\supset\psi) & \textrm{[(7),Perm.]}\\\vspace{0.1cm}

\textrm{(9)}& \varphi\supset\psi & \textrm{[(2),(7),(MP)]}\\
\end{array}
$

\hfill $\Box$

With all these syntactic resources we will prove general completeness for all the logics of ${\bf FiC^n}$.

\section{Completeness for $FiC^0$, $FiC^1$ and $FiC^2$}\label{0-1-2}

To prove that $\models_{M_n}\varphi$ implies $\vdash_{FiC^n}\varphi$ for every $n \in \omega$, we will start our work analyzing the three first logics of ${\bf FiC^n}$. We have chosen to proceed in this way, essentially, by two main reasons:

\

\noindent ${\bf (a)}$ As we said, Kalm\'ar{'}s completeness proof is based on two separated results: the first one is the {\it Technical Lemma} that relates the sets $Q_{\alpha}^w$ (which are associated to every $\alpha \in \V$ and every $M_n$-valuation $w$) to the formula $\varphi^w$. To explain successfully this process it is convenient to start with the simplest examples. Thus, we will prove that lemma for $FiC^0$ ( = $CL$) and for $FiC^1$ (= $P^1$). The case of $FiC^2$ deserves a special explanation too, because in a certain sense is the first ``original logic'' of ${\bf FiC^n}$ and therefore it will suggest the general proof to be developed later on.

\noindent ${\bf (b)}$ Once the  Technical Lemma is proved, Kalm\'ar{'}s completeness technique is completed when the {\it Cleaning Lemma} (of elimination of premises) can be applied. It is worth noting the following: the proof of such result, referred to a fixed $FiC^n$-logic, will be structured by $n$ levels (being each level a family of formal proofs). As we shall see, this imply that the proof of the Cleaning Lemma for $FiC^n$ is based on similar results for $FiC^r$ (with $r < n$); this process will be clarified in Section  \ref{completitud-general}. Thus, it is convenient to understand the internal structure of the proofs of these results in the context of the first logics of the hierarchy ${\bf FiC^n}$.
Anyway, most of the proofs presented in this section will only be sketched: we will analyze them in detail in our proof of the general case.

\

Having in mind the considerations above, let us start proving completeness for $FiC^0$.

\subsection{Completeness for $FiC^0$}

We will develop the classical result of Kalm\'ar now, using a formalism which will be coherent with the general case to be treated later:

\begin{defi} \label{transformadaFiC-0}
\rm{For every $M_0$-valuation $w:\V \to A_0$, for every $\alpha \in \V$, we define the singleton $Q_{\alpha}^{w}$ as follows:

\

\noindent If $w(\alpha)$=$0$ then $Q_{\alpha}^w$:=$\{\n \alpha\}$.

\

\noindent If $w(\alpha)$=$1$ then $Q_{\alpha}^w$:=$\{\alpha\}$.

\

\noindent In addition, for any $\varphi$ = $\varphi(\alpha_1,\dots,\alpha_m) \in L(C)$, with $\alpha_i \in \V$, $1 \leq i \leq m$, for every $M_0$-valuation 
$w: \V \to A_0$, we define
\noindent $\Delta_\varphi^w$:=$\displaystyle\bigcup_{i=1}^m Q_{\alpha_i}^w$

\

Besides, the formula $\varphi^w$ (the {\it formula associated to $\varphi$, determined by $w$}) is defined by:

\

\noindent If $w(\varphi)$ = $0$  then $\varphi^w$:=$\n\varphi$.

\

\noindent If $w(\varphi)$ = $1$ then $\varphi^w$:=$\varphi$.
}
\end{defi}

Note that, if $\psi$ is a subformula of $\varphi$, then $\Delta_{\psi}^w \su \Delta_{\varphi}^w$. We will use this fact all along the rest of the paper.

\

Next, we will compare the relations $\vdash_{FiC^0}$ and $\vdash_{CL}$ (which was defined by means of the axiomatics given in Proposition \ref{axiomas-mendelson}):

\begin{prop}\label{cl-fic-0}\rm{For every $\varphi \in L(C)$, $\vdash_{CL} \varphi$ if and only if $\vdash_{FiC^0}\varphi$.}\end{prop}

\dm Since in $AX_0$ (see Definition \ref{axiomatica}) we have (A9.0): $\varphi^{\circ}$, it is easy to see that the axioms (B1), (B2) and (B3) appearing in
Proposition \ref{axiomas-mendelson} are  $FiC^0$-theorems. So, $\vdash_{CL}\varphi$ implies $\vdash_{FiC^0}\varphi$. On the other hand, all the axioms of $\vdash_{FiC^0}$ are $CL$-theorems. From all this, 
$\vdash_{CL}$ = $\vdash_{FiC^0}$, as we expected. \hfill $\Box$

\

From the proposition above and Definition \ref{transformadaFiC-0} we obtain this well-known result, whose proof is omitted (see \cite{men:97}):

\begin{lema} \label{lematecnicoFiC0}\rm{[Technical Lemma for $FiC^0$] For every $\varphi$ = $\varphi(\alpha_1, \dots, \alpha_m)\in L(C)$, for every $FiC^0$-valuation $w$, it can be formally proved $\Delta_\varphi^w\vdash_{FiC^0}\varphi^w$.}
\end{lema}

%
%
%
%
%
%
%
%
%
%
%
%
%

Also in \cite{men:97} is presented this key result (formalized in a slightly different way):

\begin{lema} \label{limpiezaFic0} \rm{[Cleaning Lemma for $FiC^0$] Let $\Delta\cup\{\varphi, \theta\}\subseteq L(C)$. If the following conditions are verified:
\begin{itemize}
    \item[1)] $\Delta, \n\varphi\vdash_{FiC^0}\theta$ 
    \item[2)]$\Delta, \varphi \vdash_{FiC^0}\theta$ 
   \end{itemize}

\noindent Then it holds $\Delta\vdash_{FiC^0}\theta$.
}
\end{lema}

From the previous two results, it holds:

\begin{teor}\label{completitud-fic0}\rm{[Completeness for $FiC^0$] For every $\varphi \in L(C)$, $\models_{M_0}\varphi$ implies $\vdash_{FiC^0}\varphi$.
}
\end{teor}

\dm Suppose $\models_{M_0}\varphi$, with $\varphi$ = $\varphi(\alpha_1,\dots,\alpha_m)$. Consider  the set $U$ of $M_0$-valuations taking all the possible truth-values for $\alpha_1,\dots,\alpha_m$ (note that $|U|$ = $2^m$). Now, consider $w_1^1$, $w_2^1 \in U$ such that:

$(a)$ $w_1^1(\alpha_1)$ = $0$, $w_2^1(\alpha_1)$ = $1$, 

$(b)$ $w_1^1(\alpha_i)$ = $w_2^1(\alpha_i)$, for $i \neq 1$. 

\noindent Since $\models_{FiC^0}\varphi$, obviously $\varphi^{w_1^1}$ = $\varphi^{w_2^1}$ = $\varphi$ (we use Corollary \ref{tauto-no-es-atomica-2} and Definition 
\ref{transformadaFiC-0}, here). Then, by Lemma \ref{lematecnicoFiC0} (and by Definition \ref{transformadaFiC-0} again) we have:

\noindent $(1)$ $\alpha_1^{w_1^1} \cup \displaystyle\bigcup_{i=2}^{m} Q_{\alpha_i}^{w_1^1}\vdash_{FiC^0}\varphi$.  

\noindent $(2)$ $\alpha_1^{w_2^1} \cup \displaystyle\bigcup_{i=2}^{m} Q_{\alpha_i}^{w_1^1} \vdash_{FiC^0}\varphi$.

\

\noindent Considering $\Delta_{\varphi}^{w_1^1}$:= $\displaystyle\bigcup_{i=2}^{m} Q_{\alpha_i}^{w_1^1}$ we have that (from $(a)$ and $(b)$), the statements above can be written as follows:

\

\noindent $(1{'})$ $\Delta_{\varphi}^{w_1^1}, \n \alpha_1 \vdash_{FiC^0}\varphi$.

\vspace{0.2cm}

\noindent $(2{'})$ $\Delta_{\varphi}^{w_1^1}, \alpha_1 \vdash_{FiC^0}\varphi$.

\

\noindent So, from Lemma \ref{limpiezaFic0} we have $\Delta_{\varphi}^{w_1^1}\vdash_{FiC^0}\varphi$.
Repeating this process for every atomic formula $\alpha_i$ ($2 \leq i \leq m$), we have $\vdash_{FiC^0}\varphi$. \hfill $\Box$

\

In the proof above we have used {\it all} the $M_0$-valuations of the set $U$, as it is well-known. The underlying combinatorial structure 
used for the application of Lemmas  \ref{lematecnicoFiC0} and  \ref{limpiezaFic0} is also known. Because of these comments we have omitted an extensive development of the previous proof. Anyway, the interested reader can see a somewhat detailed explanation in \cite{fer:23}.

\

We emphasize here that we understood every formula $\alpha^w$ as being a singleton $Q_{\alpha}^w$ = 
$\{\alpha^w\}$ because this formalism will be necessary for the analysis of the other $FiC^n$-logics, as we shall see.

\subsection{Completeness for $FiC^{1}$}

Recall that $\models_{M_1}$ is defined by means of the $C$-matrix $M_1$=$({\bf A_1},D_1)$, with $A_1=\{(0,1),(1,0),(1,1)\}$ and $D_1$ = $\{(1,0),(1,1)\}$. The operations $\n$ and $\supset$ are given according to Figure 2 of Example \ref{ejemplos-matrices-m-n}. In addition, the axioms of $AX_1$ are simply (A1) - (A8) together with (A9.1) $(\n \varphi)^{\circ}$ and (A10.0) $(\varphi \supset \psi)^{\circ}$. With this in mind, we define: 

\begin{defi} \label{transformadaFiC1}{\rm{For any $M_1$-valuation $w:\V \to A_1$, for every $\alpha\in\V$,
the set $Q_{\alpha}^{w}$ 
is defined as follows:

\

\noindent If $w(\alpha)=(0,1)$ then $Q_{\alpha}^{w}:=\{\alpha^{\circ}, \n\alpha\}$. 

\

\noindent If $w(\alpha)=(1,0)$ then $Q_{\alpha}^{w}:=\{\alpha,\n^2\alpha\}$.

\

\noindent If $w(\alpha)=(1,1)$ then $Q_{\alpha}^{w}:=\{\alpha, \n\alpha\}$}.

\

\noindent In addition, for any $\varphi=\varphi(\alpha_1,\dots,\alpha_m)\in L(C)$, with $\alpha_i\in\V, 1\leq i\leq m$, for every $M_1$-valuation $w:\V\to A_1$, we define the set  $\Delta_\varphi^w$:=$\displaystyle\bigcup_{i=1}^{m}Q_{\alpha_i}^w$. 

\

\noindent On the other hand, the formula $\varphi^w$ 
(associated to $\varphi$ and $w$) is determined as follows:

\

\noindent If $w(\varphi)\notin D_1$ then $\varphi^w$:=$\n\varphi$.

\

\noindent If $w(\varphi)=(1,0)$ then $\varphi^w$:=$\varphi$.

\

\noindent If $w(\varphi)=(1,1)$ then 
$\varphi^w$:=$\varphi\wedge\n\varphi$.
}
\end{defi}

\begin{lema} \label{lematecnicoFiC1}\rm{[Technical Lemma for $FiC^1$] For any $\varphi$ = $\varphi(\alpha_1, \dots, \alpha_m)\in L(C)$, for every $FiC^1$-valuation $w$, it holds $\Delta_\varphi^w\vdash_{FiC^1}\varphi^w$.}
\end{lema}

\dm This result can be obtained by means of an easy adaptation of the general Technical Lemma to be demonstrated later. We omit its proof. \hfill $\Box$

\begin{lema} \label{limpiezaFic1} \rm{[Cleaning Lemma for $FiC^1$] Let $\Delta\cup\{\varphi, \theta\}\subseteq L(C)$. If the following conditions are verified:
\begin{itemize}
    \item[1)] $\Delta, \varphi^\circ, \n\varphi\vdash_{FiC^1}\theta$ 
    \item[2)]$\Delta, \varphi, \n^2\varphi\vdash_{FiC^1}\theta$ 
    \item[3)]$\Delta, \varphi, \n\varphi\vdash_{FiC^1}\theta$ 
\end{itemize}

\noindent Then it holds $\Delta\vdash_{FiC^1}\theta$.
}
\end{lema}

\dm Applying Proposition \ref{paralimpieza}.b in 2) and 3) we have $\Delta, \varphi\vdash_{FiC^1}\theta$ (I).  Then, applying Proposition \ref{paralimpieza}.a in 1) and (I), we have $\Delta\vdash_{FiC^1}\theta$. \hfill $\Box$

\

Note that each condition of Lemma \ref{limpiezaFic1}  is referred to a specific valuation $w$ (and therefore to the set $\Delta_{\varphi}^w$). So, from the previous result and from Lemma \ref{lematecnicoFiC1}, we can adapt Theorem \ref{completitud-fic0} in a natural way (using $3^m$ $M_1$-valuations, in this case). From this, we will omit the proof ot the next result.

\begin{teor}\label{completitud-fic1}\rm{[Completeness for $FiC^1$] For every $\varphi \in L(C)$, $\models_{M_1}\varphi$ implies $\vdash_{FiC^1}\varphi$.
}
\end{teor}

\subsection{Completeness for $FiC^{2}$}

It is obvious now that our approach to Kalm\'ar{'}s completeness proofs depends on the cardinality of every  set $A_n$ involved and of the axiomatics that defines $\vdash_{FiC^n}$. Let us analyze now  completeness for $FiC^2$ in a more detailed way than for the previous cases: for that, let us recall first the matrix $M_2$ and the axiomatics $AX_2$.

\

The matrix $M_2$:= $({\bf A_2},D_2)$, which determines the relation $\models_{FiC^2}$ was already developed in Examples \ref{ejemplos-conjuntos-an} and \ref{ejemplos-matrices-m-n}. We remark again that $|A_2|$ = $fb(2 + 3)$ = $5$, being the truth-values of $A_2$  $3$-tuples $\vec{a}$ = $(a_0,a_1,a_2) \in 2^3$ verifying additionally that $a_k$ = $0$ implies $a_{k+1}$ = $1$ 
($0 \leq k \leq n-1$). Besides, $\n$ and $\supset$ are indicated in Figure 3 of Example \ref{ejemplos-matrices-m-n}. 
On the other hand, and taking into account Definition \ref{axiomatica}, we have that the axiomatics $AX_2$ is constituted by the axiom schemas (A1)--(A8)
together with:

(A9.2) $(\n^2 \varphi)^{\circ}$

(A10.0) $(\varphi \supset \psi)^{\circ}$

(A10.1) $(\n (\varphi \supset \psi))^{\circ}$

\

Taking into account all this, we define:

\begin{defi} \label{transformadaFiC2nuevas}\rm{For every $FiC^2$-valuation $w: \V \to A_2$ and  every $\alpha\in\V$, the set $Q_{\alpha}^{w}$ is defined by:

\

\noindent If $w(\alpha)$=$(0,1,0)$ then $Q_{\alpha}^{w}$:=$\{\alpha^{\circ}, \n\alpha, \n^3\alpha\}$.

\

\noindent If $w(\alpha)$=$(0,1,1)$ then $Q_{\alpha}^{w}$:=$\{\alpha^{\circ}, \n\alpha,\n^2\alpha\}$.

\

\noindent If $w(\alpha)$=$(1,0,1)$ then $Q_{\alpha}^{w}$:=
$\{\alpha, (\n\alpha)^\circ, \n^2\alpha\}$.

\

\noindent If $w(\alpha)$=$(1,1,0)$ then $Q_{\alpha}^{w}$:=$\{\alpha,\n\alpha,\n^3\alpha\}$.

\

\noindent If $w(\alpha)$=$(1,1,1)$ then $Q_{\alpha}^{w}$:=$\{\alpha,\n\alpha,\n^2\alpha\}$. \footnote{We have ordered all the possible truth-values
for $w(\alpha_i)$ according to the lexicographical order $\leq_{\Pi}$ in $2^n$, restricted to $A_2$. Note that the same order is used in Definitions \ref{transformadaFiC-0} and \ref{transformadaFiC1}. Such criteria will be sustained in Section \ref{completitud-general}.}

\

\noindent In addition, for any $\varphi=\varphi(\alpha_1, \dots, \alpha_m)\in L(C)$, with $\alpha_i\in\V, \ 1\leq i\leq m$ for every $M_2$-valuation $w:\V\to A_2$ we define $\Delta_\varphi^w$:=$\displaystyle\bigcup_{i=1}^{m}Q_{\alpha_i}^w$, as before.

\

\noindent On the other hand, the formula $\varphi^w$ is defined as:

\

\noindent If $w(\varphi)\notin D_2$ then $\varphi^w$:=$\n\varphi$.

\

\noindent If $w(\varphi)=(1,0,1)$ then $\varphi^w$:=$\varphi$.

\

\noindent If $w(\varphi)$=$(1,1,a_2)$ (with $a_2\in\{0,1\}$) then 
$\varphi^w$:=$\varphi\wedge\n\varphi$.
}
\end{defi}

\noindent The reason that motivates the definition of the sets $Q_{\alpha_i}^w$ will be explained in the next section. 
%

\

The proof of the next result can be understood as a particular case of a general treatment, valid  for all the relations $\vdash_{FiC^n}$ (with $n \geq 2$),  that will be developed in Section \ref{completitud-general}. Anyway, we include such proof here because it will clarify the structure of the general result already mentioned.

\begin{lema} \label{lematecnicoFiC2.Nuevo}\rm{[Technical Lemma for $FiC^2$] For every $\varphi$=$\varphi(\alpha_1,\dots, \alpha_m)\in L(C)$, for every $M_2$-valuation $w$, it holds that $\Delta_\varphi^w\vdash_{FiC^2}\varphi^w$.}
\end{lema}

\dm Let $\varphi$=$\varphi(\alpha_1, \dots, \alpha_m)\in L(C)$, and let $w: \V \to A_2$ a $M_2$-valuation:

\

\noindent {\bf Case 1:} $\varphi\in\mathcal{V}$. 
For any possibility for $w(\varphi)$, $\varphi^w$ can be derived from $\Delta_\varphi^w$. Thus, $\Delta_\varphi^w\vdash_{FiC^2}\varphi^w$.

\

\noindent {\bf Case 2:} $\varphi=\n\psi$. Consider the following cases (and subcases):

\noindent {\bf 2.1:} $w(\psi)\notin D_2$ (and then $\psi^w$=$\n\psi=\varphi$). The subcases here are:

\noindent 2.1.1: $w(\psi)$=$(0,1,0)$. Thus, $w(\varphi)$ = $(1,0,1)$ and so $\varphi^w=\varphi$. By (IH), $\Delta_\psi^w\vdash_{FiC^2}\psi^w$=$\varphi^w$. Thus,
$\Delta_\varphi^w\vdash_{FiC^2}\varphi^w$.

\noindent 2.1.2: $w(\psi)=(0,1,1)$. This implies $w(\varphi)$=$(1,1,0)$ and then 
$\varphi^w$=$\varphi\wedge\n\varphi$. Note that, necessarily, $\psi\in\mathcal{V}$ (check Figure 3 of Example \ref{ejemplos-matrices-m-n}). 
This implies $\Delta_\psi^v$=$\{\psi^\circ,\n\psi, \n^2\psi\}$ and so $\{\varphi,\n\varphi\}\subseteq\Delta_\psi^v$. Thus, $\Delta_\varphi^w\vdash_{FiC^2}\varphi\wedge\n\varphi=\varphi^w$.

\noindent {\bf 2.2:} $w(\psi)=(1,0,1)$. Here, $\psi^w$=$\psi$ and so $\Delta_\psi^w\vdash_{FiC^2}\psi^w=\psi$, by (IH). On the other hand, $w(\varphi)$=$(0,1,0)$ and so $\varphi^w$=$\n\varphi=\n\n\psi$. Let us prove now $(\star)$: $\Delta_\psi^w\vdash_{FiC^2}\psi^\circ$ 
(for any structure of the formula $\psi$), analyzing the different possibilities:

\noindent 2.2.1: $\psi\in\mathcal{V}$; then $\psi^\circ\in\Delta_\psi^w$ and so $\Delta_\psi^w\vdash_{FiC^2}\psi^\circ$.

\noindent 2.2.2: $\psi=\n \alpha$ with $\alpha\in\mathcal{V}$. We have two possibilities here: $w(\alpha)$=$(0,1,0)$ or $w(\alpha)=(1,1,0)$. In both cases, $\n^3\alpha\in\Delta_{\alpha}^w$ = $\Delta_\psi^w$ and therefore $\Delta_{\psi}^w \vdash_{FiC^2}\n^3 \alpha$. On the other hand, by (A9.2) it holds $\vdash_{FiC^2}(\n^2\alpha)^\circ$. And, by (A8),
$\vdash_{FiC^2}(\n(\n\alpha))^\circ\supset(\n^2(\n\alpha)\supset(\n\alpha)^\circ)$. Then, $\Delta_\psi^w\vdash_{FiC^2}(\n\alpha)^\circ$=$\psi^\circ$.  

\noindent 2.2.3: If $\psi=\n^t\alpha$ with $\alpha\in\mathcal{V}$ and $t \geq 2$ then
$\vdash_{FiC^2} (\n^{2}( \n^{t-2} \alpha))^{\circ}$ (by (A9.2)). Since $(\n^{2}(\n^{t-2}\alpha))^{\circ}$ = $(\n^t \alpha)^{\circ}$ = $\psi^{\circ}$ we have then 
$\vdash_{FiC^2} \psi^{\circ}$, and therefore $\Delta_{\psi}^w \vdash_{FiC^2}\psi^{\circ}$. 

\noindent 2.2.4: $\psi$ = $\theta \supset \gamma$.

\noindent 2.2.5:  $\psi$ = $\n(\theta \supset \gamma)$.

\noindent In both cases we get $\vdash_{FiC^2} \psi^{\circ}$, applying (A10.0) and (A10.1). So,  
$\Delta_\psi^w\vdash_{FiC^2}\psi^\circ$.

\noindent 2.2.6:  $\psi$=$\n^t(\theta \supset \gamma)$, with $t\geq 2$. Reasoning as in 2.2.3 we have $\Delta_{\psi}^w \vdash_{Fic^2} \psi^{\circ}$. 

\noindent From all this, it holds ($\star$). 
In addition, $\vdash_{FiC^2}\psi^\circ\supset(\psi\supset\n\n\psi)$, by (A6). Note finally that $\Delta_\psi^w\vdash_{FiC^2}\psi$, by (IH). From all this, $\Delta_\psi^w\vdash_{FiC^2}\n\n\psi$, which implies $\Delta_\varphi^w\vdash_{FiC^2}\varphi^w$.

\noindent {\bf 2.3:} $w(\psi)$=$(1,1,0)$ and so $\psi^w$=$\psi\wedge\n\psi$.
Besides that, $w(\varphi)$=$(1,0,1)$ and then $\varphi^w$=$\varphi=\n\psi$. By (IH),
$\Delta_\psi^w\vdash_{FiC^2}\psi^w$(= $\psi\wedge\n\psi$). Since $\vdash_{FiC^2}(\psi\wedge\n\psi)\supset\n\psi$ from Corollary \ref{teoremas1}.b, we have $\Delta_\psi^w\vdash_{FiC^2}\n\psi=\varphi^w$ and so $\Delta_\varphi^w\vdash_{FiC^2}\varphi^w$.

\noindent {\bf 2.4:} $w(\psi)=(1,1,1)$. Then, $\psi^w$ = $\psi\wedge\n\psi$. Besides that, $\psi\in\mathcal{V}$, necessarily. Since 
$\{\psi, \n\psi, \n^2\psi\}$ = $\Delta_\psi^w$, applying Corollary \ref{teoremas1}.d we have $\Delta_\psi^w\vdash_{FiC^2}\n\psi\wedge\n^2\psi=\varphi^w$, since 
$w(\varphi)=(1,1,0)$. Thus, $\Delta_\varphi^w\vdash_{FiC^2}\varphi^w$.

\

\noindent{\bf Case 3:} $\varphi=\psi\supset\theta$. Depending on the different possibilities for $w(\psi)$ we have:

\noindent {\bf 3.1:} $v(\psi)\notin D_2$ (and then $\psi^w$=$\n\psi$). Here, $w(\varphi)$=$(1,0,1)$ and so $\varphi^w$=$\varphi$. We will prove $(\star)$: $\Delta_\psi^w\vdash_{FiC^2}\psi^\circ$, according to the structure of $\psi$:

\noindent 3.1.1: $\psi\in\mathcal{V}$. It is easy to see that
$\psi^\circ\in\Delta_\psi^w$. Hence, $\Delta_\psi^w\vdash_{FiC^2}\psi^\circ$.

\noindent 3.1.2: $\psi=\n^t\alpha$, with $\alpha \in \V$, $t\geq 1$. If $t\geq 2$, then $\Delta_{\psi}^w \vdash_{FiC^2}\psi^{\circ}$, by (A9.2). So, let us consider $t=1$. Note here the following: if $w(\alpha)$ = $(a_0,1,a_2)$, then $w(\psi)\in D_2$, which is not possible. So, necessarily $w(\alpha)$ = $(1,0,1)$, which implies $\{\alpha, (\n\alpha)^\circ,\n^2\alpha\}\subseteq\Delta_\psi^w$. From this, $\Delta_{\psi}^w\vdash_{FiC^2}(\n\alpha)^\circ$ (=$\psi^{\circ}$). 

\noindent 3.1.3: $\psi$=$\beta\supset\gamma$. Apply (A10.0).

\noindent 3.1.4: $\psi=\n(\beta\supset\gamma)$. Apply (A10.1).

\noindent 3.1.5: $\psi=\n^t\beta$ with $t\geq 2$. By (A9.2), it holds $\Delta_\psi^w\vdash_{FiC^2}\psi^\circ$ (the structure of $\beta$ is not important, here). 
This concludes the proof of $(\star)$.\\
No, from $(\star)$ and Proposition \ref{teoremas2}, it holds $\Delta_\psi^w\vdash_{FiC^2}\n\psi\supset(\psi\supset\theta)$. In addition, 
$\Delta_\psi^w\vdash_{FiC^2}\n\psi$, by (IH). Thus, $\Delta_\psi^w\vdash_{FiC^2}\psi\supset\theta$ and so $\Delta_\varphi^w\vdash_{FiC^2}\varphi^w$.

\noindent {\bf 3.2:} $w(\theta)=(1,0,1)$. This implies $w(\varphi)=(1,0,1)$ and so $\theta^w$=$\theta$ and $\varphi^w$=$\varphi$.
Applying (A1) and (IH), it holds
$\Delta_\varphi^w\vdash_{FiC^2}\psi\supset\theta$ (=$\varphi^w$).

\noindent {\bf 3.3:} $w(\theta)\in D_2 \setminus \{(1,0,1)\}$. So, $\theta^w$=$\theta\wedge\n\theta$
and $\varphi^w$=$\varphi$. By (IH), $\Delta_\theta^w\vdash_{FiC^2}\theta\wedge\n\theta$. By  Corollary \ref{teoremas1}.b, 
we get $\Delta_\theta^w\vdash_{FiC^2}\theta$. Applying (A1) again, 
$\Delta_\varphi^w\vdash_{FiC^2}\varphi^w$.

\noindent {\bf 3.4:} $w(\psi)\in D_2$, $w(\theta)\notin D_2$. So
$\varphi^w$=$\n\varphi$=$\n(\psi\supset\theta)$. Since $w(\theta)\notin D_2$, reasoning as in $(\star)$ in the subcase 3.1, it holds 
$\Delta_\varphi^w\vdash_{FiC^2}\theta^\circ$. 
In addition, by (IH) we get $\Delta_\varphi^w\vdash_{FiC^2}\psi$ and $\Delta_\varphi^w\vdash_{FiC^2}\n\theta$. By (A7), 
$\vdash_{FiC^2}\theta^\circ\supset[\psi\supset(\n\theta\supset(\n(\psi\supset\theta)))]$. Thus, $\Delta_\varphi^w\vdash_{FiC^2}\n(\psi\supset\theta)=\varphi^w$.

With the analyisis of this last case, the proof is finished. \hfill$\Box$

\

\begin{lema} \label{limpiezaFic2.nuevo} \rm{[Cleaning Lemma for $FiC^2$] Suppose $\Delta\cup\{\varphi, \theta\}\subseteq L(C)$. If the following conditions hold:
\begin{itemize}
    \item[1)] $\Delta, \varphi^\circ, \n\varphi, \n^3\varphi\vdash_{FiC^2}\theta$ 
    \item[2)]$\Delta, \varphi^\circ, \n\varphi, \n^2\varphi\vdash_{FiC^2}\theta$ 
    \item[3)]$\Delta, \varphi, (\n\varphi)^\circ, \n^2\varphi\vdash_{FiC^2}\theta$ 
    \item[4)]$\Delta,\varphi, \n\varphi, \n^3\varphi\vdash_{FiC^2}\theta$ 
    \item[5)]$\Delta, \varphi, \n\varphi, \n^2\varphi\vdash_{FiC^2}\theta$ 
\end{itemize}
\noindent then $\Delta\vdash_{FiC^2}\theta$.
}
\end{lema}

\dm

\noindent From 1), 2) and Proposition \ref{paralimpieza}.b, it holds $\Delta,\varphi^\circ,\n\varphi\vdash_{FiC^2}\theta$. \hfill(I)\\
From 4), 5) and Proposition \ref{paralimpieza}.b, it holds $\Delta,\varphi,\n\varphi\vdash_{FiC^2}\theta$. \hfill(II)\\
Our assumption 3) is $\Delta, \varphi, \n(\n\varphi\wedge\n^2\varphi), \n^2\varphi\vdash_{FiC^2}\theta$, actually.
Besides, applying Corollaries \ref{teoremas1}.f and \ref{teoremas1}.g to 5), we get $\Delta, \varphi, \n\varphi\wedge\n^2\varphi,\n^2\varphi\vdash_{FiC^2}\theta$. Applying Proposition \ref{paralimpieza}.b to these facts we get $\Delta, \varphi,\n^2\varphi\vdash_{FiC^2}\theta$. \hfill(III)\\
Note now that (I), (II) y (III) are the same hypotheses that appear in Lemma \ref{limpiezaFic1}.
So, we can obtain $\vdash_{FiC^2}\theta$, since in the mentioned lemma we have applied syntactic results that are {\it valid in every relation $\vdash_{FiC^n}$}. \hfill $\Box$
%
%
 %
\begin{obs}\label{comentario-anticipo-cadenas}
\rm{The step that allow us to apply the structure of Lemma \ref{limpiezaFic1} to the results (I), (II) and (III) is the underlying idea that will be generalized in the next section, as we shall see.
}
\end{obs}

We will proceed to prove completeness for $FiC^2$ in a detailed way.

\begin{teor} \label{completitud_2} \rm{If $\models_{M_2}\varphi$ then $\vdash_{FiC^2}\varphi$.}  
\end{teor}
 
\dm We consider again, for $\varphi$ = $\varphi(\alpha_1,\dots,\alpha_m)$, the set $U$ of $M_2$-valuations taking all the possible truth-values for $\alpha_1,\dots,\alpha_m$. {\it In this case, $|U|$ = $5^m$}. 
After that, we take  $5$ $M_2$-valuations $w_j^1$ ($1 \leq j \leq 5$)  such that:

$(a)$ $w_1^1(\alpha_1)$ = $(0,1,0)$; $w_2^1(\alpha_1)=(0,1,1)$; $w_3^1(\alpha_1)$ = $(1,0,1)$; $w_4^1(\alpha_1)$ = $(1,1,0)$ and $w_5^1(\alpha_1)$ = $(1,1,1)$, 

$(b)$ $w_{j_1}^1(\alpha_i)$ = $w_{j_2}^1(\alpha_i)$ for every $1 \leq j_1,j_2 \leq 5$, $i \neq 1$,

\noindent Finally, we define $\Delta_{\varphi}^{w_1^1}$:= $\displaystyle\bigcup_{i=2}^{m}\,Q_{\alpha_i}^{w_1^1}$.

\noindent Applying Lemma \ref{lematecnicoFiC2.Nuevo} and, after this,
Lemma \ref{limpiezaFic2.nuevo}, we have
$\Delta_{\varphi}^{w_1^1}\vdash_{FiC^2}\varphi$.
Repeating this process for every atomic formula $\alpha_i$ ($2 \leq i \leq m$) (and using all the $M_2$-valuations of $U$)
we have $\vdash_{FiC^2}\varphi$. \hfill $\Box$
 
\

\section{General Completeness for all the $FiC^n$-logics}\label{completitud-general}

In order to obtain the general completeness theorem, we will need to generalize Definitions \ref{transformadaFiC-0}, \ref{transformadaFiC1} and \ref{transformadaFiC2nuevas}:

%
%
%
\begin{defi} \label{transformadaFiCnnuevas}\rm{Let $n \in \omega$, fixed. For every $FiC^n$-valuation $w:\V \to A_{n}$, for every $\alpha \in \V$, we define the {\it singletons} $Q_{(\alpha,k)}^{w}$ (with $0\leq k \leq n$) as follows (using the notation $w(\alpha)$=$(a_0,a_1,\cdots,a_n)$):

\

$Q_{(\alpha,k)}^w:=\left\{
\begin{array}{ll}
\{(\n^k\alpha)^{\circ}\}& \textrm{if $a_k = 0$, $0\leq k < n$}\\
\{\n^{n+1} \alpha\} & \textrm{if $a_k = 0$, $k = n$}\\
\{\n^k \alpha \}& \textrm{if $a_k = 1$}\\
\end{array}
\right.$
%

\noindent In addition, we define $Q_{\alpha}^w$:=$\displaystyle\bigcup_{k=0}^n Q_{(\alpha,k)}^w$.

\noindent Consider now any formula $\varphi$ = $\varphi(\alpha_1,\dots,\alpha_m)$ with $\alpha_i \in \V$, $1 \leq i \leq m$. For every $M_n$-valuation $w: \V \to A_n$, we define the set $\Delta_\varphi^w$:=$\displaystyle\bigcup_{i=1}^m Q_{\alpha_i}^w$.

\noindent Finally, the {\it formula $\varphi^w$ determined by $\varphi$ and $w$} is given as follows:

\

\noindent $(a)$ If $w(\varphi)\notin D_n$ then $\varphi^w$:=$\n\varphi$.

\

\noindent $(b)$ If $w(\varphi)$ = $(1,0,a_2,\cdots,a_n)$ then $\varphi^w$:=$\varphi$.

\

\noindent $(c)$ If $w(\varphi)$ = $(1,1,a_2,\cdots,a_n)$ then $\varphi^w$:=$\varphi\wedge\n\varphi$.
}
\end{defi}  

\begin{obss}\label{observaciones-variacion-general}
\rm{With respect to the previous definition:

\

\noindent ${\bf (a)}$ The definition of the sets $Q_{(\alpha,k)}^w$ is motivated by the fact that the cardinality of the sets $Q_{\alpha}^w$ changes, according to $n$. For instance, in the context of $\vdash_{FiC^0}$ the sets $Q_{\alpha}^w$ are singletons, meanwhile in $\vdash_{FiC^1}$ the sets $Q_{\alpha}^w$   are pairs, and so on.

\noindent ${\bf (b)}$  Also note that if $\varphi\in \V$ then $\Delta_{\varphi}^w$ = $Q_{\varphi}^w$.

\noindent ${\bf (c)}$ With respect to the definition of $\varphi^w$, it should be clear that condition $(c)$ in Definition \ref{transformadaFiCnnuevas} is not applied when $n$ = $0$. From this and ${\bf (a)}$, the definition above generalize in an adequate way the Definitions \ref{transformadaFiC-0}, \ref{transformadaFiC1} and \ref{transformadaFiC2nuevas}.
}
\end{obss}

\begin{lema}\label{tecnico-todos-n}
\rm{[General Technical Lemma] For any $n \in \omega$, for every $M_n$-valuation $w: \V \to A_n$, for every $\varphi$ = $\varphi(\alpha_1,\dots,\alpha_m)$, it holds that $\Delta_\varphi^w \vdash_{FiC^n}\varphi^w$.}
\end{lema}

\noindent \dm The case $n$ = $0$ 
was  already proved in Lemma \ref{lematecnicoFiC0}. The proof for the case $n$ = $1$, stated in Lemma \ref{lematecnicoFiC1}, can be adapted (with little changes) from the case $n \geq 2$, which will prove in the sequel. 
By structural induction on the complexity of $\varphi$= $\varphi(\alpha_1,\dots,\alpha_m)$, we have:

\

\noindent {\bf Case 1:} $\varphi\in\mathcal{V}$, and so $\Delta_{\varphi}^w=Q_{\varphi}^w$. We analize the following subcases, according to $w(\varphi)$ = $(a_0,\dots,a_n)$:

\noindent{\bf 1.1:} $w(\varphi)=(0,1,\dots)$. In this case, $\varphi^w$ = $\n \varphi$.

\noindent{\bf 1.2:} $w(\varphi)=(1,0,\dots)$. In this case, $\varphi^w$ = $\varphi$.

\noindent In both subcases $\varphi^w\in Q_\varphi^{w}$ and then $\Delta_\varphi^w \vdash_{FiC^n}\varphi^w$.

\noindent{\bf 1.3:} $w(\varphi)=(1,1,\dots)$. Here, $\varphi^w$ = $\varphi \wedge \n \varphi$. In addition, $\{\varphi,\n \varphi\}\subseteq\Delta_{\varphi}^w$. Applying 
Corollary \ref{teoremas1}.d, we get  $\Delta_\varphi^w \vdash_{FiC^n}\varphi^w$ again.

\

\noindent {\bf Case 2:} $\varphi$ = $\n \psi$. We consider now the different possibilities for $w(\psi)$ = $(a_0,\dots,a_n)$.

\noindent {\bf 2.1:} $w(\psi)\notin D_n$ (and so $\psi^w=\n\psi=\varphi$). Now:

\noindent 2.1.1: $w(\psi)=(0,1,0,\dots)$. So, $w(\varphi)=(1,0,1,\dots)$ and $\varphi^w=\varphi$. By (IH), $\Delta_\psi^w\vdash_{FiC^n}\psi^w$ (=$\varphi$). Since  $\Delta_\psi^w\subseteq\Delta_\varphi^w$, we get $\Delta_\varphi^w\vdash_{FiC^n}\varphi^w$.

\noindent 2.1.2: $w(\psi)=(0,1,1,\dots)$. From this, $w(\varphi)=(1,1,0,\dots)$ and then 
$\varphi^w$=$\varphi\wedge\n\varphi$. \\
Because of the structure of $w(\psi)$, 
$\psi$ = $\n^t\alpha$, with $\alpha \in \V$ and $0 \leq t \leq n-2$.
From this we can infer two facts:

\noindent $(i)$ $\Delta_{\varphi}^w$ = $\Delta_{\psi}^w$ = $\Delta_{\alpha}^w$=$Q_\alpha^w$.

\noindent $(ii)$ $w(\alpha)$ = $(\dots, b_{t+1}, b_{t+2},\dots)$, with $b_{t+1}$ = $b_{t+2}$ = $1$.

\noindent From $(ii)$ and Definition \ref{transformadaFiCnnuevas}, we have
$\varphi$ = $\n \psi$ =  $\n^{t+1} \alpha \in Q_{(\alpha, t+1)}^w$ and, at the same time,
$\n \varphi$ = $\n^2 \psi$ =  $\n^{t+2} \alpha \in Q_{(\alpha, t+2)}^w$
and so, by $(i)$, $\Delta_{\varphi}^w \vdash_{FiC^n}\varphi$, $\Delta_{\varphi}^w \vdash_{FiC^n}\n \varphi$. Then, $\Delta_{\varphi}^w \vdash_{FiC^n}\varphi^w$ (use
Corollary \ref{teoremas1}.d here).

\noindent {\bf 2.2:} $w(\psi)=(1,0,\dots)$. More accurately, $w(\psi)=(1,0,1,\dots)$, considering Definition \ref{def-equivalentes-An}. From this, $\psi^w$=$\psi$, $w(\varphi)$=$(0,1,\dots)$ and $\varphi^w$=$\n\varphi$=$\n\n\psi$. By (IH), $\Delta_{\psi}^w \vdash_{FiC^n}
\psi$. Let us prove that $\Delta_{\psi}^w \vdash_{FiC^n}\psi^\circ$:

\noindent 2.2.1: $\psi\in\mathcal{V}$. So, $\{
(\n\psi)^\circ,\n^2 \psi\}\subseteq\Delta_\psi^w$. Applying (A8) we have $\Delta_\psi^w\vdash_{FiC^n}\psi^\circ$.\\
2.2.2: $\psi$=$\n\alpha$, with $\alpha\in\mathcal{V}$. It can happen $w(\alpha)$=$(0,1,0,\dots)$ or $w(\alpha)$=$(1,1,0,\dots)$. In both cases we have $\{(\n^2\alpha)^\circ,\n^3\alpha\}\subseteq\Delta_\alpha^w$. From this and from (A8) again it holds $\Delta_\alpha^w\vdash_{FiC^n}(\n\alpha)^\circ$. That is, $\Delta_\psi^w\vdash_{FiC^n}\psi^\circ$.\\
2.2.3: $\psi$=$\n^t\alpha$, with $\alpha\in\mathcal{V}$, $2\leq t\leq n-1$. Hence, $w(\alpha)$=$(\dots,b_t,b_{t+1},\dots)$ with $b_t$=$1$, 
$b_{t+1}$=$0$. Note here that, if $t \leq n-2$, we have $\{(\n^{t+1}\alpha)^\circ,\n^{t+2}\alpha\}\subseteq\Delta_\alpha^w$. This inclusion is valid when $t$ = 
$n-1$, too (in both cases, because Definition \ref{transformadaFiCnnuevas}). Note now that, from (A8), it holds $\vdash_{FiC^n}(\n^{t+1}\alpha)^\circ\supset(\n^{t+2}\alpha\supset(\n^t\alpha)^\circ)$. Thus, $\Delta_\psi^w\vdash_{FiC^n}\psi^\circ$.

\noindent 2.2.4: $\psi$=$\n^t\alpha$, with $\alpha\in\mathcal{V}$ and $t\geq n$. By (A9.n), $\Delta_\psi^w\vdash_{FiC^n}\psi^\circ$.

\noindent 2.2.5: $\psi$=$\n^t(\theta\supset\gamma)$, with $t\in\omega$.\\
If $0\leq t\leq n-1$ then $\Delta_\psi^w\vdash_{FiC^n}\psi^\circ$ by (A10.0),(A10.1), $\dots$, (A10.n-1). If $t\geq n$, apply (A9.n).\\
Thus, we have proven that, for any form of $\psi$, it holds $\Delta_\psi^w\vdash_{FiC^n}\psi^\circ$. Then, applying (A6), $\vdash_{FiC^n}
\psi\supset\n\n\psi
$. Since by (IH) it holds $\Delta_\psi^w\vdash_{FiC^n}\psi$, then we get $\Delta_\psi^w\vdash_{FiC^n}\n\n\psi$. In other words, $\Delta_\varphi^w\vdash_{FiC^n}\varphi^w$.

\noindent {\bf 2.3:} $w(\psi)$=$(1,1,0,\dots)$. So, $w(\varphi)$=$(1,0,1,\dots)$. From these facts, $\psi^w$=$\psi\wedge\n\psi$ and $\varphi^w$=$\varphi$=
$\n\psi$. By (IH), $\Delta_\psi^w\vdash_{FiC^n}\psi\wedge\n\psi$. By Corollary \ref{teoremas1}.b, it holds $\Delta_\psi^w\vdash_{FiC^n}\n\psi$. That is, $\Delta_\varphi^w\vdash_{FiC^n}\varphi^w$.

\noindent {\bf 2.4:} $w(\psi)$=$(1,1,1,\dots)$ (and so $\psi^w=\psi\wedge\n\psi$). In addition, $w(\varphi)=(1,1,\dots)$ and therefore 
$\varphi^w$=$\varphi\wedge\n\varphi=\n\psi\wedge\n\n\psi$. 
This can happen only if $\psi$ = $\n^t \alpha$, with $\alpha \in \V$ and $0\leq t \leq n-2$. This implies that 
$w(\alpha)$ = $(\dots, b_t, b_{t+1}, b_{t+2},\dots)$, with $b_t$ = $b_{t+1}$ = $b_{t+2}$ = $1$. From this, 
$\{\n^t \alpha, \n^{t+1}\alpha,\n^{t+2}\alpha\}$ = $\{\psi,\n \psi,\n^2 \psi\} \su Q_{\alpha}^w=Q_{\psi}^w=Q_{\varphi}^w=\Delta_{\varphi}^w$. Therefore, 
$\Delta_{\varphi}^w\vdash_{FiC^n}\varphi$ and also  $\Delta_{\varphi}^w\vdash_{FiC^n}\n \varphi$.
Applying Corollary \ref{teoremas1}.d, we have $\Delta_\varphi^w\vdash_{FiC^n}
\varphi^w$.

\

\noindent{\bf Case 3:} $\varphi=\psi\supset\theta$.
\\
\noindent {\bf 3.1:} $w(\psi)\notin D_n$ (and so $\psi^w=\n\psi$). Besides, $w(\varphi)$ = $(1,0,1,\dots)$, which implies $\varphi^w$ = $\varphi$.
Let us prove $(\star)$ $\Delta_\psi^w\vdash_{FiC^n}\psi^\circ$, analyzing the following possibilities:

\noindent 3.1.1: $\psi$ = $\n^t\alpha$, with $\alpha \in \V$, $0\leq t\leq n-1$. Since $w(\psi)$=$(0,1,\dots)$, it holds $w(\alpha)$=$(\dots,b_t,b_{t+1},\dots)$ with $b_t$=$0$, $b_{t+1}$=$1$. So, $(\n^t\alpha)^\circ\in Q_\alpha^w$, which implies $\Delta_\psi^w\vdash_{FiC^n}\psi^{\circ}$. 

\noindent 3.1.2: $\psi$=$\n^t (\delta\supset \gamma)$, with $0 \leq t \leq n-1$. Then, $\Delta_{\psi}^w \vdash_{FiC^n}\psi^{\circ}$, using the axioms (A10.0), (A10.1), $\dots$, (A10.n-1). 

\noindent 3.1.3: $\psi$=$\n^t \delta$, with $t \geq n$. Apply (A9.n) here.

\noindent Thus, we have proven $(\star)$ for all the possible cases. From this and Proposition \ref{teoremas2}, it holds $\Delta_\psi^w\vdash_{FiC^n}\n\psi\supset(\psi\supset\theta)$. From this, and since $\Delta_\psi^w\vdash_{FiC^n}\n\psi$ by (IH), we have $\Delta_{\varphi}^w \vdash_{FiC^n}\varphi^w$.

\noindent {\bf 3.2:} $w(\theta)$=$(1,0,\dots)$. In this case, $\theta^w=\theta$. 
By (IH), $\Delta_\theta^w\vdash_{FiC^n}\theta$. By (A1), $\vdash_{FiC^n}\theta\supset(\psi\supset\theta)$. Thus, $\Delta_\theta^w\vdash_{FiC^n}\psi\supset\theta$. In addition, $w(\varphi)$=$(1,0,\dots)$, which implies $\varphi^w=\varphi$. Therefore, $\Delta_\varphi^w\vdash_{FiC^n}\varphi^w$. 

\noindent {\bf 3.3:} $w(\theta)\in D_n \setminus \{(1,0,\dots)\}$. So, $\theta^w$=$\theta\wedge\n\theta$, $w(\varphi)$=$(1,0,\dots)$ and $\varphi^w=\varphi$. By (IH), 
$\Delta_\theta^w\vdash_{FiC^n}\theta\wedge\n\theta$ and then $\Delta_\theta^w\vdash_{FiC^n}\theta$, by Corollary \ref{teoremas1}.a. From this and (A1), 
$\Delta_\theta^w\vdash_{FiC^n}\psi\supset\theta$. In other words, $\Delta_\varphi^w\vdash_{FiC^n}\varphi^w$. 

\noindent {\bf 3.4:} $w(\psi)\in D_n$, $w(\theta)\notin D_n$. So, $w(\varphi)\notin D_n$ and then $\varphi^w$=$\n\varphi$=$\n(\psi\supset\theta)$. Since $w(\theta)\notin D_n$, it holds $\Delta_\varphi^w\vdash_{FiC^n}\theta^\circ$ (proceed as in $(\star)$ of {\bf 3.1}). Besides, applying (IH) and, eventually, 
Corollary \ref{teoremas1}.a, we have $\Delta_\varphi^w\vdash_{FiC^n}\psi$ and $\Delta_\varphi^w\vdash_{FiC^n}\n\theta$. Since by 
(A7) we have 
$\vdash_{FiC^n}\theta^\circ\supset[\psi\supset(\n\theta\supset(\n(\psi\supset\theta)))]$, we conclude 
$\Delta_\varphi^w\vdash_{FiC^n}\n(\psi\supset\theta)$=$\varphi^w$. 
This concludes the proof.
\hfill $\Box$

\

The next step of the general proof of completeness is the generalization of the Cleaning Lemmas already proved. Realize here that, even when these results are of syntactic character, the number of conditions in each one of them depends on the values of the respective $M_n$-matrices involved. More specifically, the Cleaning Lemma related to $\vdash_{FiC^n}$ will be stated using $fb(n+3)$ hypotheses. This makes sense because this kind of results is applied to all the possible truth-values for $w(\alpha)$, with $\alpha \in \V$. Besides that, recall the recursive definition given in Proposition \ref{soportes-ciu-n-general}, which relates the sets $A_n$ and $A_{n-1}$. This relationship can be explained in a somewhat accurate way as follows:

\begin{defi}\label{empalmes-an-an+1}
\rm{For every $n \in \omega$, we define the following subsets of the sets 
$A_n$ and $A_{n-1}$:

\noindent ${(a)}$ First of all, $A_n$ = $A_{(n,0)} \cup A_{(n,1)}$ with $A_{(n,0)}$:= $\{\vec{a}\in A_n: a_n = 0\}$ and $A_{(n,1)}$:= $\{\vec{a}\in A_n: a_n = 1\}$.
It is easy to see that $|A_{(n,0)}|$ = $fb(n+1)$ and $|A_{(n,1)}|$ = $fb(n+2)$. 

\noindent ${(b)}$ For every truth-value $\vec{a}$ = $(a_0,\dots, a_{n-1}, a_{n}) \in A_{n}$ we define the truth-value $\vec{a}{\,'}$ := $(a_0,\dots,a_{n-1})\in A_{n-1}$. Note here that $\{\vec{a}{\,'}: \vec{a}\in A_{n}\}$ = $A_{n-1}$, actually. So, $|\{\vec{a}{\,'}: \vec{a}\in A_{n}\}|$ = $fb(n+2)$. 

\noindent ${(c)}$ On the other hand, from every $\vec{a}$ = $(a_0,\dots, a_{n-1}) \in A_{n-1}$ we define the following truth-values of $A_{n}$ (this definition will depend on the form of $\vec{a}$):

$(c.1)$ If $\vec{a} \in A_{(n-1,0)}$, we define the truth-value $\vec{a}^{\,\ast}$: 
= $(a_0,\dots,0,1)\in A_{n}$.
In addition, we define the set $A_{n}^{\, \ast}$: = $\{\vec{a}^{\, \ast}: \vec{a}\in A_{(n-1,0)}\}$. 

$(c.2)$ If $\vec{a} \in A_{(n-1,1)}$, then we define the following {\it pair} of truth-values:

$\vec{a}^{\, 0}$: = $(a_0,\dots,a_{n-1},0)$ = $(a_0,\dots,1,0)$;

$\vec{a}^{\, 1}$: = $(a_0,\dots,a_{n-1},1)$ = $(a_0,\dots,1,1)$.

\noindent $(d)$ Finally, we define $A_{n}^{\, 0}$ := $\{\vec{a}^{\, 0}: \vec{a}\in A_{(n-1,1)}\}$ and 
$A_{n}^{\, 1}$ := $\{\vec{a}^{\, 1}: \vec{a}\in A_{(n-1,1)}\}$. Note here that $A_{(n,0)}$= $A_{n}^{\, 0}$.
}
\end{defi}

\begin{obs}\label{cardinalidades-an}
\rm{About the sets defined above in ${(c)}$ note the following:

\noindent $-$ $|A_{n}^{\, \ast}|$ = $fb(n)$.

\noindent $-$ $|A_{n}^{\, 0}|$ = $|A_{n}^{\, 1}|$ =  $fb(n+1)$.

\noindent $-$ $A_{(n, 1)}$ = $A_{n}^{\, \ast} \cup A_{n}^{\, 1}$. 

From all this, $A_{n}$ = $A_{(n,0)} \cup A_{(n,1)}$ = $A_{n}^{\, 0} \cup (
A_{n}^{\, 1} \cup A_{n}^{\, \ast})$, which implies $|A_{(n)}|$ = $2 \cdot fb(n+1) + fb(n)$ = $fb(n+3)$, as it was expected.}
\end{obs}

Taking into account these comments we can index the sets already defined:

\begin{notacion}\label{notacion-subdivididos}\rm{For every $n \in \omega$, the following subsets of $A_{n}$ can be indexed in this way:

$-$ $A_{(n,0)}$ = $\{\vec{a}_k = (a_0^k,a_1^k,\dots,a_{n-1}^k,0)\}_{1 \leq k \leq fb(n+1)}$; 

$-$ $A_{(n,1)}$ = $\{\vec{a}_k = (a_0^k,a_1^k,\dots,a_{n-1}^k,1)\}_{1 \leq k \leq fb(n+2)}$; 

$-$ $A_{n}^{\, \ast}$ =  $\{\vec{a}_j = (a_0^j,a_1^j,\dots,a_{n-2}^j,0,1)\}_{1 \leq j \leq fb(n)}$;

$-$ $A_{n}^{\, 0}$ =  $\{\vec{a}_j = (a_0^j,a_1^j,\dots,a_{n-2}^j,1,0)\}_{1 \leq j \leq fb(n+1)}$;

$-$ $A_{n}^{\, 1}$ =  $\{\vec{a}_j = (a_0^j,a_1^j,\dots,a_{n-2}^j,1,1)\}_{1 \leq j \leq fb(n+1)}$;
}
\end{notacion}

Besides that, we can relate $M_{n}$-valuations to $M_{n-1}$-valuations as follows:

\begin{defi} \label{w'-victor} {\rm Let $n \geq 1$  and let $w:\mathcal{V}\rightarrow A_{n}$ be an $M_{n}$-valuation.
The {\it $M_{n-1}$-valuation} $w':\mathcal{V}\rightarrow A_{n-1}$  is defined, for every $\alpha \in \V$, as follows: if
$w(\alpha)$=$\vec{a}$, then $w'(\alpha)$=$\vec{a}{\, '}$, cf. Definition \ref{empalmes-an-an+1} $(b)$.

}
\end{defi}

From this definition we can relate the sets $Q_{\alpha}^{w}$ and $Q_{\alpha}^{w{'}}$ (see Definition \ref{transformadaFiCnnuevas}), for every $\alpha \in \V$. The proof of the next result is obvious.

\begin{prop}\label{inclusión.Q-victor} {\rm For every $M_{n}$-valuation $w: \V \to A_{n}$, for every $\alpha \in \V$, it holds $Q_\alpha^{w'}\subseteq Q_\alpha^w$. Moreover:

\noindent (a) If $w(\alpha)$=$(a_0,a_1,\dots,1,0)$ then $Q_\alpha^w$ = $Q_\alpha^{w'}\cup\{\n^{n+1}\alpha\}$.

\noindent (b) If $w(\alpha)$=$(a_0,a_1,\dots,1,1)$ then $Q_\alpha^w$ = $Q_\alpha^{w'}\cup\{\n^{n}\alpha\}$.

\noindent (c) If $w(\alpha)$=$(a_0,a_1,\dots,0,1)$ then $Q_\alpha^w$ = $Q_\alpha^{w'}\cup\{(\n^{n-1}\alpha)^\circ\}$.
}
\end{prop}

We can establish the general result, now:

\begin{lema}\label{limpgral}\rm{[General Cleaning Lemma] For every $n \in \omega$, for every $\Delta \cup \{\theta\} \su L(C)$, for every $\alpha \in \V$: if there is a family $U$ of $M_n$-valuations verifying:

$(a)$ $\{w(\alpha)\}_{w \in U}$ = $A_n$,

$(b)$ If $w_1 \neq w_2$ then $w_1(\alpha) \neq w_2(\alpha)$, for every $\{w_1, w_2\} \su U$,

$(c)$ $\Delta \cup Q_{\alpha}^w \vdash_{FiC^n}\theta$ for every $w \in U$,

\noindent then  $\Delta \vdash_{FiC^n}\theta$.
}
\end{lema}

\dm Note first that, from $(a)$ and $(b)$, $|U|$ = $fb(n+3)$. We divide the proof in three cases: 

\noindent \underline{Case $A_0$}: It is easy to see here that $(a)$, $(b)$ and $(c)$ imply the hypotheses of Lemma \ref{limpiezaFic0}. So, 
$\Delta \vdash_{FiC^0}\theta$.

\noindent \underline{Case $A_1$}: As above, taking into account Lemma \ref{limpiezaFic1}, we have $\Delta \vdash_{FiC^1}\theta$.

\noindent \underline{Case $A_{n}$, with $n \geq 2$}: We can consider the sets $U$ =  $\{w_r\}_{1 \leq r \leq fb(n+3)}$ and $A_{n}$ = $\{w_r(\alpha)\}_{1 \leq r \leq fb(n+3)}$.
Taking into account Remark \ref{cardinalidades-an}, Notation \ref{notacion-subdivididos} $(a)$ and $(b)$, the set $U$ of $M_n$-valuations can be subdivided as follows: $U$ = $U^0 \cup U^1 \cup U^{\ast}$, with:

\

\noindent $(0.k)$ $U^0$ = $\{w^{(0,k)}\}_{1 \leq k \leq fb(n+1)}$ (and $w^{(k,0)}(\alpha)$ = $\vec{a}^{(0,k)} \in A_{n}^{0}$); 

\noindent $(1.k)$ $U^1$ = $\{w^{(1,k)}\}_{1 \leq k \leq fb(n+1)}$ (and $w^{(k,1)}(\alpha)$ = $\vec{a}^{(1,k)} \in A_{n}^{1}$);
 
\noindent $(\ast.j)$ $U^{\ast}$ = $\{w^{(\ast, j)}\}_{1 \leq j \leq fb(n)}$ (and $w^{(\ast,j)}(\alpha)$ = $\vec{a}^{(\ast,j)} \in A_{n}^{\,\ast}$);

\

\noindent From this and $(c)$, the $M_n$-valuations of $U$ determine $fb(n+3)$ formal proofs that can be classified following the same criteria as above. Therefore,

\

\noindent $(0.k)$ $\Delta \cup Q_{\alpha}^{w^{(0,k)}} \vdash_{FiC^n}\theta$, with $1 \leq k \leq fb(n+1)$;

\noindent $(1.k)$ $\Delta \cup Q_{\alpha}^{w^{(1,k)}} \vdash_{FiC^n}\theta$, with $1 \leq k \leq fb(n+1)$;
 
\noindent $(\ast.j)$ $\Delta \cup Q_{\alpha}^{w^{(\ast,j)}} \vdash_{FiC^n}\theta$, with $1 \leq j \leq fb(n)$.

\

Taking into account the truth-values $\vec{a}^{(0,k)}$, $\vec{a}^{(1,k)}$ and $\vec{a}^{(\ast,j)}$ which determined those proofs we get (from Proposition \ref{inclusión.Q-victor}):

\

\noindent $(0.k)$ $\Delta \cup Q_\alpha^{w^{(0,k){'}}}\cup\{\n^{n+1}\alpha\} \vdash_{FiC^n}\theta$, with $1 \leq k \leq fb(n+1)$;

\noindent $(1.k)$ $\Delta \cup Q_\alpha^{w^{(1,k){'}}}\cup \{\n^{n}\alpha\} \vdash_{FiC^n}\theta$, with $1 \leq k \leq fb(n+1)$;
 
\noindent $(\ast.j)$ $\Delta \cup Q_\alpha^{w^{(\ast,j){'}}}\cup \{(\n^{n-1}\alpha)^\circ\} \vdash_{FiC^n}\theta$, with $1 \leq j \leq fb(n)$.

\

Now, for every $ 1 \leq k \leq fb(n+1)$ and Proposition \ref{paralimpieza}.b we have $fb(n+1)$ new formal proofs of the form $\Delta \cup Q_\alpha^{w^{(1,k){'}}} \vdash_{FiC^n}\theta$  \hfill (I)

\

In addition, note that there are $fb(n)$ truth-values in $A_n^1$ of the form $\vec{a}$ = $(\dots,1,1,1)$. Such truth-values will be indicated as $\vec{a}^{\,(1.k_j)}$, with $1 \leq j \leq fb(n)$. They determine the maps $w^{(1.k_j)} \in U^1$, from  which we obtain $fb(n)$ formal proofs of the form $(1.k_j)$ $\Delta \cup Q_\alpha^{w^{(1.k_j){'}}}\cup \{\n^{n}\alpha\} \vdash_{FiC^n}\theta$.

\

Using Corollary \ref{teoremas1} and Proposition \ref{paralimpieza}, is possible to compare now the proofs $(\ast.j)$ and $(1.k_j)$, for every $1 \leq j \leq fb(n)$,  to obtain $fb(n)$ formal proofs of the form 
$\Delta \cup Q_\alpha^{w^{(\ast,j){'}}} \vdash_{FiC^n}\theta$ \hfill (II)

\

The essential fact of the proof is the following: (I) and (II) together constitute a family $F_{n-1}$ of formal proofs, with cardinality $fb(n) + fb(n+1)$ = 
$fb(n+2)$. We can proceed now following the same reasoning already applied, generating so a  new family $F_{n-2}$ of formal proofs (always in the context of $AX_n$), with cardinality 
$fb(n+1)$, in this case. If this process is applied repeteadly, we obtain a sequence of families $F_n, F_{n-1},\dots$ of formal proofs, with decreasing cardinality. When we arrive to the family $F_0$ (constituted by $fb(0 + 3)$ = $2$ formal proofs), we apply the same structure of Lemma \ref{limpiezaFic0}  (but in the context of $AX_n$), from which we can infer that $\Delta \vdash_{FiC^n}\theta$. \hfill $\Box$

\

We emphasize, once again, the fact that all the formal proofs used in the previous demonstration were obtained in the context of $AX_n$. In this sense, Proposition \ref{paralimpieza}, which is essential for the proof of the result above, is valid for every $n \in \omega$. The next example describes our reasoning in a more precise way:

\begin{exem}\label{fic321}
\rm{Consider the relation $\vdash_{FiC^3}$ determined by the axiomatics $AX_3$ and suppose that there is a family $U$ of $8$ (= $fb(3 +3)$) $M_3$-valuations, determined by the truth-values of $A_3$, verifying all the hypotheses of the previous lemma. Let us subdivide $U$ = $U^0 \cup U^1 \cup U^{\ast}$ as follows (we will indicate the truth-value $w(\alpha)$ for every $M_3$-valuation $w \in U$):

\begin{center} $U^0 \left\{
\begin{array}{ll}
w^{(0.1)}(\alpha) = & (0,1,1,0)\\
w^{(0.2)}(\alpha) = &(1,0,1,0)\\
w^{(0.3)}(\alpha) = &(1,1,1,0)\\
\end{array}
\right.
$
\hspace{1cm}
$U^1 \left\{
\begin{array}{ll}
w^{(1.1)}(\alpha) = & (0,1,1,1)\\
w^{(1.2)}(\alpha) = &(1,0,1,1)\\
w^{(1.3)}(\alpha) = &(1,1,1,1)\\
\end{array}
\right.
$

\

\

$U^{\ast} \left\{
\begin{array}{ll}
w^{(\ast.1)}(\alpha) = & (0,1,0,1)\\
w^{(\ast.2)}(\alpha) = &(1,1,0,1)\\
\end{array}
\right.
$
\end{center}  

From Lemma \ref{tecnico-todos-n} we have the family $F_3$ of $8$ formal proofs indicated below:

\

$F_3 \left\{
\begin{array}{rll}
(0.1)_3 & \Delta, \alpha^{\circ}, \n \alpha, \n^2 \alpha, \n^4 \alpha & \vdash_{FiC^3}\theta \\
(0.2)_3 & \Delta, \alpha, (\n \alpha)^{\circ}, \n^2 \alpha, \n^4 \alpha & \vdash_{FiC^3}\theta \\
(0.3)_3 & \Delta, \alpha, \n \alpha, \n^2 \alpha, \n^4 \alpha & \vdash_{FiC^3}\theta \\\\
(1.1)_3 & \Delta, \alpha^{\circ}, \n \alpha, \n^2 \alpha, \n^3 \alpha & \vdash_{FiC^3}\theta \\
(1.2)_3 & \Delta,  \alpha, (\n \alpha)^{\circ}, \n^2 \alpha, \n^3 \alpha & \vdash_{FiC^3}\theta \\
(1.3)_3 & \Delta, \alpha, \n \alpha, \n^2 \alpha, \n^3 \alpha  & \vdash_{FiC^3}\theta \\\\
(\ast.1)_3 & \Delta, \alpha^{\circ}, \n \alpha, (\n^2 \alpha)^{\circ}, \n^3 \alpha & \vdash_{FiC^3}\theta \\
(\ast.2)_3 & \Delta, \alpha, \n \alpha, (\n^2 \alpha)^{\circ}, \n^3 \alpha & \vdash_{FiC^3}\theta \\
\end{array}
\right.
$

\

Using the family $F_3$ and Proposition \ref{paralimpieza}, we get a new family $F_2$ with $5$ (= $fb(5)$) formal proofs. Every one is associated to an specific truth-value of $A_2$, which will suggest the next subdivision:

\

$F_2 \left\{
\begin{array}{rlll}
(0.1)_2 & \Delta, \alpha^{\circ}, \n \alpha, \n^3 \alpha & \vdash_{FiC^3}\theta & \textrm{(from $(\ast.1)_3$ and $(1.1)_3$ 
)} \\
(0.2)_2 & \Delta,  \alpha, \n \alpha, \n^3 \alpha & \vdash_{FiC^3}\theta & \textrm{(from $(\ast.2)_3$ and $(1.3)_3$
)}\\\\
(1.1)_2 & \Delta, \alpha^{\circ}, \n \alpha, \n^2 \alpha & \vdash_{FiC^3}\theta & \textrm{(from $(0.1)_3$ and $(1.1)_3$
)}\\
(1.2)_2 & \Delta, \alpha, \n \alpha, \n^2 \alpha  & \vdash_{FiC^3}\theta & \textrm{(from $(0.3)_3$ and $(1.3)_3$ 
)} \\\\
(\ast.1)_2 & \Delta, \alpha, (\n \alpha)^{\circ}, \n^2 \alpha & \vdash_{FiC^3}\theta & \textrm{(from $(0.2)_3$ and $(1.2)_3$ 
)}
\end{array}
\right.
$

\

From the previous family we obtain this new one:

\

$F_1 \left\{
\begin{array}{rlll}
(0)_1 & \Delta, \alpha, \n^2 \alpha & \vdash_{FiC^3}\theta & \textrm{(from $(\ast.1)_2$ and $(1.2)_2$ 
)} \\\\
(1)_1 & \Delta,  \alpha, \n \alpha & \vdash_{FiC^3}\theta & \textrm{(from $(0.2)_2$ and $(1.2)_2$
)}\\\\
(\ast)_1 & \Delta, \alpha^{\circ}, \n \alpha & \vdash_{FiC^3}\theta & \textrm{(from $(0.1)_2$ and $(1.1)_2$)}\\
\end{array}
\right.
$

\

Finally, we obtain:

\

$F_0 \left\{
\begin{array}{rlll}
(a) & \Delta, \n \alpha & \vdash_{FiC^3}\theta & \textrm{(from $(\ast.1)_2$ and $(1.2)_2$)}\\
(b) & \Delta,  \alpha & \vdash_{FiC^3}\theta & \textrm{(from $(0.2)_2$ and $(1.2)_2$
)}\\
\end{array}
\right.
$
%

\

and so $\vdash_{FiC^3} \theta$.}
\end{exem}

\begin{teor}\label{completitud-completa-ficn}
\rm{For every $n \in \omega$, $\models_{M_n}\varphi$ implies $\vdash_{FiC^n}\varphi$}
\end{teor}

\dm The proof is the usual one, and it generalizes Theorems \ref{completitud-fic0}, \ref{completitud-fic1} and \ref{completitud_2}. Starting from $\models_{FiC^n}\varphi$, with $\varphi$ = $\varphi(\alpha_1,\dots,\alpha_m)$, we consider a set $U$  of $M_n$-valuations, which assign all the possible combinations of truth-values to the atomic formulas $\alpha_1,\dots,\alpha_m$ (and then $|U|$ = $|A_n|^m$ = $fb(n+3)^m$). Then, we take a subset $U^1$: = 
$\{w_1^1,\dots,w_{fb(n+3)}^1\}$, with $w_{j_1}^{1}(\alpha_1) \neq w_{j_2}^1(\alpha_1)$ if $j_1 \neq j_2$, and $w_{j_1}^1(\alpha_i)$ = $w_{j_2}^1(\alpha_i)$, for every $1 \leq j_1$, $j_2 \leq fb(n+3)$, every $2 \leq i \leq m$.

If we define $\Delta_\varphi^{w}$ := 
$\displaystyle\bigcup_{i = 2}^m  Q_{\alpha_i}^w$ (where $w$ is {\it any map in $U^1$}, without risk of confusion), we
have, by Lemma \ref{tecnico-todos-n} (and using that $\models_{M_n}\varphi$), the following $fb(n+3)$ formal proofs:

\

$(r)$ $\Delta_\varphi^{w_r} \cup Q_{\alpha_1}^{w_r^1}\vdash_{FiC^n}\varphi$, for every $1 \leq r \leq fb(n+3)$. 

\

All these proofs together verify the hypotheses of Lemma \ref{limpgral}, and so we have $\Delta_\varphi^{w_r} \vdash_{FiC^n}\varphi$. As we mentioned before, this process can be repeated using  all the $M_n$-valuations of 
$U$. From all these applications of the same procedure, that allows us ``to eliminate'', in the formal proofs so obtained, the hypotheses related to $\alpha_2, \dots, \alpha_m$, we obtain $\vdash_{FiC^n} \varphi$. \hfill $\Box$

\

Summarizing (from Theorems \ref{correccion} and \ref{completitud-completa-ficn}):

\begin{teor}\label{completitud-total}
\rm{For every $n \in \omega$, $\vdash_{FiC^n}\varphi$ if and only if $\models_{FiC^n}\varphi$.}
\end{teor}

From the previous general result we can obtain:

\begin{teor}\label{completitud-fuerte}
\rm{For every $\Gamma \cup \{\varphi\}\su L(C)$, $\Gamma \vdash_{FiC^n} \varphi$ if and only if $\Gamma \models_{FiC^n}\varphi$.}
\end{teor} 

The previous theorem is valid because both relations $\models_{M_n}$ and $\vdash_{FiC^n}$ are monotonic, finitary and verify Deduction Theorem. 

\section{Completeness of $FiC^n$ with respect to the Bivaluation Semantics}\label{completitud-para-bival}

From the previous results and from the fact that $\models_{M_n}$ =  $\models_{S_n}$, it is obvious that $\Gamma \vdash_{FiC^n}\varphi$ if and only if $\Gamma \models_{S_n} \varphi$. Anyway, it is worth explaining this result in a more detailed way because of the following reasons: since every bivaluation of $S_n$ determines {\it in a natural way} an $M_n$-valuation (and vice versa), it is obvious that the sets $Q_{\alpha}^w$ (resp. formulas $\varphi^w$), referred to $M_n$-valuations $w$, can be adapted to sets $Q_{\alpha}^v$ (resp. formulas $\varphi^v$) related to bivaluations $v \in S_n$. This process will be explained below.

\begin{defi} \label{transformada-bival-v}\rm{For every $S_n$-bivaluation $v:L(C) \to \{0,1\}$,  for every  
$\alpha \in \V$, we define the singletons $Q_{(\alpha,k)}^{v}$ (with $0\leq k \leq n$) as follows (considering all the possibilites mentioned in Lemma \ref{v-determina-wv}):

\vspace{0.2cm}

$Q_{(\alpha,k)}^v:=\left\{
\begin{array}{ll}
\{(\n^k\alpha)^{\circ}\}& \textrm{if $v(\n^k \alpha) = 0$, $0\leq k < n$ }\\
\{\n^{n+1} \alpha\} & \textrm{if $v (\n^n \alpha) = 0$ }\\
\{\n^k \alpha \}& \textrm{if $v(\n^k \alpha)$ = $1$ }\\
\end{array}
\right.$

\vspace{0.2cm}

\noindent In addition, we define $Q_{\alpha}^v:=\displaystyle\bigcup_{k=0}^n Q_{(\alpha,k)}^v$. 

\noindent Finally, for every $\varphi$=$\varphi(\alpha_1, \dots, \alpha_m)\in L(C)$ we define the set $\Delta_\varphi^v$:=$\displaystyle\bigcup_{i=1}^m Q_{\alpha_i}^v$, and the formula  $\varphi^v$ in this way:

\

If $v(\varphi)$=$1$ and $v(\n \varphi)$ = $0$, then $\varphi^v:=\varphi$.

\

If $v(\varphi)$ = $1$ and $v(\n \varphi)$ = $1$, then $\varphi^v:=\varphi\wedge\n\varphi$.

\

If $v(\varphi)$ = $0$, then $\varphi^v:=\n\varphi$.}
\end{defi}

The definition above makes sense because the relation between $v$ and $w_v$. Moreover, taking into account Lemma \ref{v-determina-wv}, it is possible to demonstrate the next result:

\begin{lema}\label{tecnico-sn}
\rm{For any $n\in\omega$, for any $S_n$-bivaluation $v: L(C) \to \{0,1\}$, it holds that $\Delta_\varphi^v \vdash_{FiC^n}\varphi^v$.}
\end{lema}

We remark now the following fact: for every $\alpha \in \V$ there exist $fb(n+3)$ possible $FiC^n$-bivaluations (depending on $v(\alpha),\dots, v(\n^n \alpha)$ and on the requirements given in Definition \ref{ficn-logicas}). So, to determine if it is valid $\models_{S_n} \varphi$, with $\varphi$ = $\varphi(\alpha_1,\dots,\alpha_m)$, are sufficient and necessary $fb(n+3)^m$ $FiC^n$-bivaluations. Moreover, we can adapt Lemma \ref{limpgral} and Theorem \ref{completitud-completa-ficn} considering  sets $U$ constituted by $FiC^n$-bivaluations. In conclusion,

\begin{teor}\label{comp-biv} \rm{$\models_{S_n} \varphi$ implies $\vdash_{FiC^n}$.}
\end{teor}

On the other hand, soundness is also verified:

\begin{teor}\label{correccion-biv}\rm{$\vdash_{FiC^n}\varphi$ implies $\models_{S_n}\varphi$.}
\end{teor}

\dm It can be proved that, if $\varphi$ is an axiom (cf. Definition \ref{axiomatica}) then $v(\varphi)$ = $1$ for any $v \in S_n$ (here, it is possible to adapt the analysis of $v(\varphi)$ from the considerations related to $w_v(\varphi)$). In addition, it is easy to prove that every $v \in S_n$ preserves Modus Ponens. \hfill $\Box$

\

From Theorems \ref{comp-biv} and \ref{correccion-biv}, (weak) completeness is demonstrated. Moreover, since $\models_{M_n}$ = $\models_{S_n}$ we get, from Theorem \ref{completitud-fuerte}:

\begin{teor}\label{corre-comp-sn}
\rm{$\Gamma \vdash_{FiC^n} \varphi$ if and only if $\models_{S_n}\varphi$.
}
\end{teor}

\section{Conclusions}

In this paper we have proposed a general axiomatics $AX_n$, for every $FiC^n$-logic, and we have also proved general results of soundness and completeness, with respect to the matrix semantics $M_n$. These general results involve several technical challenges, since the growing of the cardinalities of the sets $A_n$ of truth-values of each $M_n$-matrix  depends on Fibonacci sequence $fb(n)$. This kind of technical difficulties is related to the different {\it Technical Lemmas} proved all along this paper. Moreover, the more difficult result was related to the so-called {\it General Cleaning Lemma}, since its demonstration involves a ``chain'' of families of formal proofs, which depends, ultimately, of $fb(n)$.

On the other hand, we remark the underlying motivation sketched in Section \ref{completitud-para-bival}. Even when the $M_n$-matrices worked as a ``bridge'', the results showed in that section suggest that Kalm\'ar{'}s method can be adapted to other logics defined by bivaluated semantics (possibly with additional 
conditions). Moreover, it would also be desirable to adapt this kind of results to (semantically) finitary logics, too.

Finally we remark that it will be interesting the study of the problem of the characterization of the family ${\bf Ciu^n}$ by means of (finite) matrices. In any case, the logics of this family could be characterized by {\it non deterministic matrices} (or $N$matrices), a more general notion introduced by A. Avron and I. Lev (see \cite{avr:lev:05}). Since this kind of structures was already applied in the context of paraconsistent bivaluated logics (see \cite{con:25}, for instance), our last remark highlights the interesting technical aspects
that should be studied in the context of the families analyzed here.

%
%

\section*{Funding statement}

This work was supported by Consejo Nacional de Investigaciones Cient{\'\i}ficas y T\'ecnicas (CONICET-Argentina)  and a subvention
of Cicitca - UNSJ (National University of San Juan, Argentina) [21/F1305]. In addition, the first author has a doctoral fellowship by (CONICET-Argentina).

\end{document}